\documentclass[11pt]{article}
\usepackage[top=2.54cm, bottom=2.54cm, left=2.5cm, right=2.5cm]{geometry}
\usepackage{lineno}

\usepackage[T1]{fontenc}
\usepackage[utf8]{inputenc}
\usepackage{lmodern}
\usepackage{microtype}

\usepackage[tbtags]{mathtools}
\usepackage{amssymb}
\usepackage{amsthm}

\usepackage{enumitem}
\usepackage{aliascnt}
\usepackage{booktabs}

\usepackage{xcolor}
\usepackage[numbers,sort&compress]{natbib}
\usepackage[colorlinks=true, linkcolor=blue, citecolor=blue, urlcolor=magenta]{hyperref}
\usepackage[nameinlink,capitalize]{cleveref}

\newcommand{\tp}[1]{\boldsymbol{#1}}

\allowdisplaybreaks[4]
\numberwithin{equation}{section}

\theoremstyle{plain}
\newtheorem{theorem}{Theorem}[section]

\newaliascnt{lemma}{theorem}
\newtheorem{lemma}[lemma]{Lemma}
\aliascntresetthe{lemma}

\newaliascnt{proposition}{theorem}

\aliascntresetthe{proposition}

\newaliascnt{corollary}{theorem}
\newtheorem{corollary}[corollary]{Corollary}
\aliascntresetthe{corollary}

\newaliascnt{claim}{theorem}

\aliascntresetthe{claim}

\theoremstyle{definition}
\newaliascnt{definition}{theorem}
\newtheorem{definition}[definition]{Definition}
\aliascntresetthe{definition}

\newaliascnt{problem}{theorem}
\newtheorem{problem}[problem]{Problem}
\aliascntresetthe{problem}

\theoremstyle{remark}
\newaliascnt{remark}{theorem}

\aliascntresetthe{remark}

\crefname{theorem}{Theorem}{Theorems}
\crefname{lemma}{Lemma}{Lemmas}
\crefname{proposition}{Proposition}{Propositions}
\crefname{corollary}{Corollary}{Corollaries}
\crefname{claim}{Claim}{Claims}
\crefname{definition}{Definition}{Definitions}
\crefname{problem}{Problem}{Problems}
\crefname{remark}{Remark}{Remarks}
\crefname{appendix}{Appendix}{Appendices}
\Crefname{appendix}{Appendix}{Appendices}

\newcommand{\cA}{\mathcal A}
\newcommand{\cB}{\mathcal B}
\newcommand{\cC}{\mathcal C}
\newcommand{\cD}{\mathcal D}
\newcommand{\cT}{\mathcal T}
\newcommand{\cU}{\mathcal U}
\newcommand{\cP}{\mathcal P}
\newcommand{\cQ}{\mathcal Q}
\newcommand{\ex}{\operatorname{ex}}
\DeclareMathOperator{\rev}{rev}
\newcommand{\Cyc}[2]{C^{(#1)}_{#2}}
\newcommand{\Fam}[2]{\mathcal F^{(#1)}_{#2}}
\newcommand{\pipal}[1]{\pi^{\mathrm{pal}}_{#1}}
\newcommand{\dotcup}{\mathbin{\dot\cup}}
\setlist[enumerate]{itemsep=2pt,topsep=5pt}
\title{Uniform Tur\'an densities of tight cycles in hypergraphs}

\author{Ander Lamaison\thanks{Universidad Pública de Navarra, Edificio Las Encinas, Campus de Arrosadía, 31006 Pamplona, Spain. Email: \texttt{ander.lamaison@unavarra.es}.}
\and Guowei Sun\thanks{School of Mathematics, Shandong University, Jinan, 250100, China. Email: \texttt{gwsun@mail.sdu.edu.cn}.}
\and Wenling Zhou \thanks{School of Mathematics, Shandong University, Jinan, Shandong 250100, China. Research supported by the National Natural Science Foundation of China (12401457),  Shandong Provincial Natural Science Foundation (ZR2024QA067), China Postdoctoral Science Foundation (2024M761780), and Young Talent of Lifting engineering for Science and Technology in Shandong, China (SDAST2025QTA074).  Email: \texttt{gracezhou@sdu.edu.cn}.}}

\date{}

\begin{document}
\maketitle
\begin{abstract}
For $k\ge 3$, the $(k-2)$-uniform Tur\'an density $\pi_{k-2}(F)$
of a $k$-graph $F$ is the supremum of $d$ for which there are
arbitrarily large $F$-free $k$-graphs that are uniformly $d$-dense
with respect to the $k$-vertex cliques of every $(k-2)$-graph on the
same vertex set.
For integers $\ell>k$, let $\Cyc{k}{\ell}$ denote the
$k$-uniform tight cycle of length $\ell$.
Buci\'c, Cooper, Kr\'al', Mohr, and Munh\'a Correia determined
$\pi_1(\Cyc{3}{\ell})$ for every $\ell\ge5$ with $3\nmid\ell$.
We extend their result to higher uniformities for all
sufficiently long tight cycles. More precisely, for every
$k\ge4$, there exists an integer $\ell(k)$ such that, for every
$\ell\ge\ell(k)$ with $k\nmid\ell$,
\[
\pi_{k-2}(\Cyc{k}{\ell})=
\begin{cases}
1/8,&k=4\text{ and }\ell\text{ is odd},\\
(k-1)^{k-1}/k^k,&\text{otherwise}.
\end{cases}
\]
The proof has two parts. We first determine the uniform Tur\'an density of
the infinite family of tight cycles in each residue class
modulo $k$. We then establish a bounded-length reduction
for palette colorings that allows us to pass from cycle
families to individual cycles.

\medskip
\noindent\textbf{Keywords:} Uniform Tur\'an density, tight cycle, palette.
\end{abstract}

\section{Introduction}\label{sec:introduction}

\subsection{Tur\'an densities of tight cycles}

Given an integer $k\ge 2$, a \emph{$k$-uniform hypergraph}, or
\emph{$k$-graph}, is a pair $H=(V,E)$ with $E\subseteq\binom Vk$.
For a $k$-graph $F$, the \emph{Tur\'an number} $\ex(n,F)$ is the
maximum number of edges in an $n$-vertex $k$-graph that contains no
copy of $F$. A standard averaging argument shows that
$\ex(n,F)/\binom nk$ is non-increasing in $n$. Therefore, one often focuses on the \emph{Tur\'an density} of $F$, defined by
\[
\pi(F)=\lim_{n\to \infty}
\frac{\ex(n, F)}{\binom{n}{k}}.
\]

For a family $\mathcal F$ of $k$-graphs, we define
$\ex(n,\mathcal F)$ and $\pi(\mathcal F)$ analogously,
where an $\mathcal F$-free $k$-graph contains no member
of $\mathcal F$ as a subgraph.

The Erd\H{o}s--Stone--Simonovits
theorem~\cite{ErdosStone,ErdosSimonovits} determines the
Tur\'an density of every graph in terms of its chromatic
number. The corresponding problem for hypergraphs is much
less understood; see the survey of Keevash~\cite{KeevashSurvey}.
In particular, Tur\'an's conjecture that
$\pi(K_4^{(3)})=5/9$ remains open.
The tetrahedron $K_4^{(3)}$ is also the shortest
$3$-uniform tight cycle.

For integers $\ell>k\ge3$, the
\emph{$k$-uniform tight cycle} $\Cyc{k}{\ell}$ has vertices
$v_0,\ldots,v_{\ell-1}$ and edges
$\{v_i,\ldots,v_{i+k-1}\}$ for $i\in\mathbb Z_\ell$, with
subscripts taken modulo $\ell$.
If $k\mid\ell$, then $\Cyc{k}{\ell}$ is $k$-partite,
and hence $\pi(\Cyc{k}{\ell})=0$ by a result of
Erd\H{o}s~\cite{ErdosMultipartite}.
When $k\nmid\ell$ the problem is much harder. For $k=3$, Kam\v{c}ev,
Letzter, and Pokrovskiy~\cite{KamcevLetzterPokrovskiy} proved that
$\pi(\Cyc{3}{\ell})=2\sqrt3-3$ for all sufficiently large $\ell$ with
$3\nmid\ell$, and Bodn\'ar, Le\'on, Liu, and
Pikhurko~\cite{BodnarLeonLiuPikhurko} extended this to every
$\ell\ge7$ with $3\nmid\ell$. In uniformity four, Sankar~\cite{Sankar} proved that
$\pi(\Cyc{4}{\ell})=1/2$ for all sufficiently large $\ell$ with
$4\nmid\ell$, and Chen, Hou, Liu, Zhang, and
Zhao~\cite{ChenHouLiuZhangZhao} showed that the same value holds for
every $\ell\ge10$ with $\ell\equiv2\pmod4$.

\subsection{Uniform Tur\'an densities}

Most known and conjectured extremal constructions for hypergraph
Tur\'an problems contain independent sets of linear size. For this
reason Erd\H{o}s and S\'os~\cite{ErdosSos} suggested studying
$F$-free $3$-graphs that are uniformly dense on all large vertex
subsets. For higher
uniformities, Reiher, R\"odl, and Schacht introduced a hierarchy of
density conditions, in which the edge density is measured on the
cliques of lower-uniformity hypergraphs~\cite{RRSMantel,RRSSomeRemarks};
see also the survey~\cite{ReiherSurvey}. We work with the
$(k-2)$-uniform condition, which is the highest uniformity
level which yields non-trivial density values, and follow the notation
of~\cite{LinWangZhou,LinSunWangZhou}.

For a $(k-2)$-graph $G$, let $\mathcal K_k(G)$ be the family of
$k$-sets that span a complete $(k-2)$-graph in $G$. Given
$d\in[0,1]$ and $\mu>0$, a $k$-graph $H$ on $n$ vertices is
\emph{$(d,\mu,k-2)$-dense} if
\[
 |E(H)\cap\mathcal K_k(G)|\geq d|\mathcal K_k(G)|-\mu n^k
\]
for every $(k-2)$-graph $G$ on $V(H)$. For a family $\mathcal F$ of
$k$-graphs, the \emph{$(k-2)$-uniform Tur\'an density}
$\pi_{k-2}(\mathcal F)$ is the supremum of all $d$ such that, for
every $\mu>0$ and every $n_0\in\mathbb N$, there is an
$\mathcal F$-free $(d,\mu,k-2)$-dense $k$-graph on at least $n_0$
vertices; we write $\pi_{k-2}(F)$ for $\pi_{k-2}(\{F\})$. When $k=3$,
a $1$-graph is simply a vertex subset $U$ and
$\mathcal K_3(G)=\binom U3$, so $\pi_1$ is the uniform Tur\'an density
introduced by Erd\H{o}s and S\'os. Choosing $G$ complete shows that
$\pi_{k-2}(\mathcal F)\leq\pi(\mathcal F)$.

In the 1980s, Erd\H{o}s and S\'os~\cite{ErdosSos}
asked to determine $\pi_1(K_4^{(3)})$ and
$\pi_1(K_4^{(3)-})$, where $K_4^{(3)-}$ is obtained
from $K_4^{(3)}$ by deleting one edge.
The lower bound $\pi_1(K_4^{(3)-})\ge1/4$ follows from
a construction of Erd\H{o}s and Hajnal~\cite{ErdosHajnal1972},
and the matching upper bound was proved independently by
Glebov, Kr\'al', and Volec~\cite{GlebovKralVolec} and
Reiher, R\"odl, and Schacht~\cite{RRSK4minus}.
R\"odl~\cite{Rodl1986} established the lower bound
$\pi_1(K_4^{(3)})\ge1/2$ in 1986.
The matching upper bound was proved by Kielak,
Kr\'al', Lamaison, Liu, Shu, and Wu~\cite{KielakEtAlTetrahedron}
and, by a different method, by Buci\'c~\cite{BucicTetrahedron}.
For general $k$, Reiher, R\"odl, and
Schacht~\cite{RRSZero} characterized the $k$-graphs $F$
with $\pi_{k-2}(F)=0$ and proved that every positive
value of $\pi_{k-2}$ is at least $k^{-k}$.
The bound is attained for $k=3$ by a construction of
Garbe, Kr\'al', and Lamaison~\cite{GarbeKralLamaison},
and for every $k\ge3$ by Lin, Wang, and
Zhou~\cite{LinWangZhou}.
Further exact results have been obtained for extensions
of the broken tetrahedron~\cite{ChenSchulke,26Zhou},
hypergraphs of uniform Tur\'an density
$8/27$~\cite{GarbeEtAl}, and stars~\cite{LamaisonWu,star-linzhou}.
Tight cycles are among the few natural families of
hypergraphs for which the uniform Tur\'an density is known
exactly. Buci\'c, Cooper, Kr\'al', Mohr, and Munh\'a
Correia~\cite{BucicEtAl} proved that, for every $\ell\ge5$,
\[
 \pi_1(\Cyc{3}{\ell})=
 \begin{cases}
 4/27,&3\nmid\ell,\\
 0,&3\mid\ell.
 \end{cases}
\]
In particular, all tight cycles of length at least five
not divisible by three have the same uniform Tur\'an
density. This raises the question of whether the same
phenomenon occurs in higher uniformities.

\subsection{Main results}

In this paper, we determine the $(k-2)$-uniform Tur\'an density of
sufficiently long $k$-uniform tight cycles for every $k\ge4$.

\begin{theorem}\label{thm:main}
For every integer $k\ge4$, there exists an integer $\ell(k)$
such that, for every integer $\ell\ge\ell(k)$,
\begin{equation}\label{eq:main}
 \pi_{k-2}(\Cyc{k}{\ell})=
 \begin{cases}
 0,&k\mid\ell,\\
 1/8,&k=4\text{ and }\ell\text{ is odd},\\
 (k-1)^{k-1}/k^k,&\text{otherwise}.
 \end{cases}
\end{equation}
\end{theorem}

The case $k\mid\ell$ follows immediately from
$\pi_{k-2}(\Cyc{k}{\ell})\le\pi(\Cyc{k}{\ell})=0$.
For $k=3$, the expression $(k-1)^{k-1}/k^k$ equals $4/27$,
so the general positive value in \cref{thm:main} extends
the result of~\cite{BucicEtAl} to higher uniformities.
The only exception occurs for $k=4$, where odd lengths
have density $1/8$ instead of $27/256$.

We prove \cref{thm:main} by first determining the density of the
family of tight cycles in each nonzero residue class modulo $k$.
For $k\ge3$ and $r\in[k-1]$, let
\[
 \Fam{k}{r}=\{\Cyc{k}{\ell}:\ell>k,\ \ell\equiv r\pmod k\}
 \quad\text{and}\quad
 \delta_{k,r}=\begin{cases}
 1/8,&k=4\text{ and }r\in\{1,3\},\\
 (k-1)^{k-1}/k^k,&\text{otherwise}.
 \end{cases}
\]

\begin{theorem}\label{thm:all-families}
For every integer $k\geq4$ and every $r\in[k-1]$,
\[
 \pi_{k-2}(\Fam{k}{r})=\delta_{k,r}.
\]
\end{theorem}

To pass from $\Fam{k}{r}$ to a cycle of prescribed length, we
bound the length of a shortest cycle in the family colored by a
palette of density greater than $\pi_{k-2}(\Fam{k}{r})$. The bound
depends only on $k$, independently of both the number of colors and
the excess over the family density. A homomorphism then transfers
the coloring to every longer cycle in the same residue class.

\begin{theorem}\label{thm:family-to-cycle}
For every integer $k\ge3$, there exists an integer $L(k)$
such that, for every integer $\ell\ge L(k)$ with
$\ell\equiv r\pmod k$ and $r\in[k-1]$,
\[
 \pi_{k-2}(\Cyc{k}{\ell})
 =\pi_{k-2}(\Fam{k}{r}).
\]
\end{theorem}

For nonzero residues modulo $k$, \cref{thm:all-families,thm:family-to-cycle}
give $\pi_{k-2}(\Cyc{k}{\ell})=\delta_{k,r}$ for sufficiently large
$\ell\equiv r\pmod k$. Together with the zero density when $k\mid\ell$,
this yields \cref{thm:main}.

\subsection{Proof strategy and organization}

We work throughout with the language of palettes, which we
now describe informally. A \emph{$k$-palette} consists of a finite
set of colors and a set of admissible ordered $k$-tuples of colors.
This gives a probabilistic construction. Color the $(k-1)$-subsets
of a linearly ordered vertex set independently and uniformly, and
take a $k$-set as an edge if the colors of the $(k-1)$-subsets
obtained by deleting its vertices in increasing order form an
admissible tuple. Constructions of this type go back to
R\"odl~\cite{Rodl1986}. Lamaison~\cite{Lamaison} proved that such
constructions determine the uniform Tur\'an density of every
$3$-graph. Lin, Sun, Wang, and Zhou~\cite{LinSunWangZhou} extended
the result to the $(k-2)$-uniform Tur\'an density of families of
$k$-graphs (\cref{thm:palette-density}). Consequently, a lower bound
for $\pi_{k-2}$ is given by a palette that colors no cycle of the
relevant class, and an upper bound requires showing that every
palette of larger density colors such a cycle. We also allow
different weights on the colors; the maximum weighted density of a
palette is its \emph{Lagrangian}. Palettes and their Lagrangians
also appear in recent work on the set of possible uniform Tur\'an
densities~\cite{KingSalesSchulke,KingPigaSalesSchulke} and on palette
classification~\cite{KralEtAl,LinSunWangZhou}.

\paragraph{Two lower-bound constructions.}
In the first palette, the admissible tuples are
those whose first $k-1$ entries lie in a set of $k-1$ colors and whose
last entry is a further color. It has density $(k-1)^{k-1}/k^k$, and
following the position of the largest vertex around a colored tight
cycle shows that the length of the cycle must be divisible by $k$
(\cref{prop:max-lower}). For even $k$ there is a second palette, with
two alternating tuples. A parity argument on the vertex order shows
that it colors only tight cycles of even length, and its density is
$2^{1-k}$ (\cref{lem:alternating-lower}). For $k=4$ this exceeds
$(k-1)^{k-1}/k^k=27/256$, whereas for $k\ge5$ it is smaller. This
explains the exceptional value in \cref{thm:main}.

\paragraph{The family upper bounds.}
For $k=4$ we use a characterization of
Sankar~\cite[Theorem~3.4]{Sankar}, obtained in his work on the
Tur\'an density of long $4$-uniform tight cycles: a $4$-graph is
$\Fam{4}{r}$-hom-free if and only if its ordered edges admit an
accordant coloring by a certain finite $S_4$-set. We translate this
characterization into a finite palette (\cref{lem:accordant-palette}). By
palette classification, $\pi_2(\Fam{4}{r})$ is then equal to the
Lagrangian of this palette (\cref{prop:finite-lagrangian}), and it
remains to compute it. The palette is built from the actions of the
symmetric group $S_4$ on sets of size two, four, and six, and
elementary estimates give $27/256$ for $r=2$ and $1/8$ for
$r\in\{1,3\}$.

For $k\geq5$, we work directly with palettes. By cycle extension it
suffices to consider a palette $\cP=(\cC, \cT)$ that colors no member of $\Fam{k}{1}$.
We group the admissible tuples using the \emph{tuple graph}
$G_{\mathrm{tup}}(\cP)$, whose vertices are the admissible tuples
of the palette $\cP$.
Write $\tp{t}=(t_1,\ldots,t_k)$ for a tuple with entries $t_j$.
Two distinct tuples $\tp{t}$ and $\tp{u}$ are adjacent if $t_j=u_j$
for some $j\in[k]$. This agreement lets us switch from $\tp{t}$ to
$\tp{u}$ on consecutive cycle edges when their shared $(k-1)$-set
has coordinate $j$ in both edges. Using suitable vertex orders, we
show that within each component of the tuple graph, the sets of
colors appearing in the first and last coordinates are disjoint.

If $d(\cP)>(k-1)^{k-1}/k^k$, then H\"older's
inequality gives a large connected component $K$. The size of $K$
and coordinate separation together yield a partition of the color
set into $\cA$ and $\cB$. After reversing the coordinate order if
necessary, each tuple in $K$ has its first $k-1$ entries in $\cB$
and its last entry in $\cA$. Thus $K\subseteq\mathcal T^*$, where
$\mathcal T^*=\cB^{k-1}\times\cA$.

We compare the admissible tuples outside $K$ with the tuples in
$\mathcal T^*$ that are missing from $K$. Short-cycle obstructions
give $|\cT\setminus K|\leq|\mathcal T^*\setminus K|$. Adding $|K|$
to both sides gives $|\cT|\leq|\mathcal T^*|$. If $\alpha$ is the
fraction of colors in $\cA$, the product has density
$\alpha(1-\alpha)^{k-1}$, which is at most $(k-1)^{k-1}/k^k$.

\paragraph{From a family to a prescribed cycle.}
Fix a palette $\cP=(\cC,\cT)$ with $d(\cP)>\pi_{k-2}(\Fam{k}{r})$.
To reduce the number of colors, we use the \emph{color graph}
$G_{\mathrm{col}}(\cP)$ on $\cC$. Two distinct colors $c$ and $d$
are adjacent if there are two tuples of $\cT$ that differ only in one coordinate,
where their entries are $c$ and $d$. Restricting $\cP$ to the support
of a maximizing weighting preserves its Lagrangian. The color graph
of this restriction has independence number at most $1/\lambda(\cP)$
(\cref{lem:color-graph}). The lower bound on the family density then
gives bounds in terms of $k$ on the number and diameters of its
components.

Identifying the colors in each component gives a palette $\cQ$ with
$\lambda(\cQ)\geq\lambda(\cP)$, so $\cQ$ colors a member of
$\Fam{k}{r}$. In a sufficiently long such cycle, a pigeonhole
argument gives two shared $(k-1)$-sets with the same color and
relative order pattern, at positions congruent modulo $k$.
Splicing at these sets shortens the cycle while preserving the
coloring and the length modulo $k$ (\cref{lem:shorten-cycle}).

For each edge of the shortened cycle, fix a tuple of $\cP$ that
projects to its tuple in $\cQ$. For any two consecutive edges, the
chosen tuples assign colors from the same component of the color
graph to their common $(k-1)$-set. A shortest path between these
colors gives a tight path joining the two edges. By
\cref{lem:lift-cycle}, gluing these paths along their end edges
gives a $\cP$-colored cycle in $\Fam{k}{r}$ whose length is bounded
in terms of $k$ alone. Extending this cycle by multiples of $k$ gives
a $\cP$-coloring of every sufficiently long cycle in the same
residue class (\cref{cor:cycle-extension}).

\paragraph{Organization.}
\Cref{sec:preliminaries} collects the palette tools used throughout.
We prove the family lower bounds in \cref{sec:lower-bounds} and the
upper bounds in \cref{sec:four,sec:higher}.
\Cref{sec:individual} proves the family-to-cycle theorem and deduces
\cref{thm:main}.

\section{Preliminaries}\label{sec:preliminaries}

In this section we fix notation, recall the palette framework
of~\cite{Lamaison,LinSunWangZhou}, and derive the consequences we need, including cycle extension and the Lagrangian formulation of
uniform Tur\'an density.

\subsection{Notation}
For a positive integer $m$, let $[m]=\{1,\ldots,m\}$ and
$\mathbb Z_m=\mathbb Z/m\mathbb Z$. For a finite set $V$, write
$\binom Vr$ for the family of its $r$-subsets. The \emph{shadow} of
a $k$-graph $H$ is
$\partial H=\bigcup_{e\in E(H)}\binom e{k-1}$.
A \emph{homomorphism} $h:F\to H$ is a map $V(F)\to V(H)$ such that
$h(e)\in E(H)$ for every $e\in E(F)$. In particular, $h$ is
injective on each edge. We call $H$ \emph{$\mathcal F$-hom-free} if
no member of $\mathcal F$ admits a homomorphism to $H$.

For a tight cycle $\Cyc{k}{L}$ we always use the cyclic
vertex list $v_0,\ldots,v_{L-1}$, the edges
$e_i=\{v_i,\ldots,v_{i+k-1}\}$, and the intersections
\[
 S_i=e_i\cap e_{i+1}=\{v_{i+1},\ldots,v_{i+k-1}\}
 \qquad(i\in\mathbb Z_L).
\]
If $L\geq k+2$, two distinct edges share a $(k-1)$-set only when
they are consecutive, and that set is then their intersection $S_i$.
Hence, to color the shadow of $\Cyc{k}{L}$ it suffices to assign a
color tuple to each edge in such a way that consecutive edges
prescribe the same color for $S_i$. Most colorings of tight cycles
in this paper are constructed in this way.

For nonnegative integers $u,q$, we write
$(u)_q=u(u-1)\cdots(u-q+1)$ for the falling factorial, with
$(u)_0=1$, and for a graph $G$ we write $\alpha(G)$ for its
independence number.

\subsection{Palettes and palette colorings}
We follow Lin, Sun, Wang, and Zhou~\cite{LinSunWangZhou} in defining
$k$-palettes and palette colorings.
\begin{definition}\label{def:palette}
A \emph{$k$-palette} is a pair $\cP=(\cC,\cT)$, where $\cC$ is a
finite nonempty set of colors and $\cT\subseteq\cC^k$ is a set of
admissible ordered tuples. Its \emph{density} is
$d(\cP)=|\cT|/|\cC|^k$.
A $k$-graph $F$ is \emph{$\cP$-colorable} if there exist a linear
order $\prec$ on $V(F)$ and a map
$\varphi:\partial F\to\cC$ such that, for each edge
$e=\{x_1\prec\cdots\prec x_k\}$,
\[
 \bigl(\varphi(e\setminus\{x_1\}),\ldots,
       \varphi(e\setminus\{x_k\})\bigr)\in\cT.
\]
We also say that $\cP$ \emph{colors} $F$. A palette colors a family
if it colors at least one member of that family.
\end{definition}
Thus, the coordinate of a $(k-1)$-subset of an edge is the
position of the deleted vertex. Equivalently, one may take $\varphi$ to be defined on
$\binom{V(F)}{k-1}$, since the colors of the $(k-1)$-sets
outside $\partial F$ are irrelevant. When $k$ is fixed we simply speak of
palettes.

The connection with uniform Tur\'an densities comes from the
following random construction. Color the $(k-1)$-sets of a large
ordered vertex set independently and uniformly from $\cC$, and take
as edges precisely the $k$-sets with admissible color tuples. For every fixed $\mu>0$, this gives
a $(d(\cP),\mu,k-2)$-dense $k$-graph with probability tending to
one~\cite{Lamaison,LinSunWangZhou}. If $\cP$ colors no member of
$\mathcal F$, every resulting hypergraph is $\mathcal F$-free.
Following~\cite{LinSunWangZhou}, define the \emph{palette Tur\'an
density} by
\[
 \pipal{k}(\mathcal F)=
 \sup\{d(\cP):\cP\text{ is a $k$-palette coloring no member of }
 \mathcal F\}.
\]
(The subscript $k$ refers to the length of the tuples, whereas the
subscript of $\pi_{k-2}$ refers to the density condition.) The random
construction shows that
$\pi_{k-2}(\mathcal F)\geq\pipal{k}(\mathcal F)$. The reverse
inequality was proved by Lamaison~\cite{Lamaison} for a single
$3$-graph and by Lin, Sun, Wang, and Zhou in the following general
form; it is the starting point for all our upper bounds.

\begin{theorem}[{\cite[Theorem~1.4]{LinSunWangZhou}}]\label{thm:palette-density}
For every $k\geq3$ and every family $\mathcal F$ of $k$-graphs,
\[
 \pi_{k-2}(\mathcal F)=\pipal{k}(\mathcal F).
\]
\end{theorem}

A \emph{palette homomorphism} from $\cP=(\cC,\cT)$ to
$\cQ=(\cD,\cU)$ is a map $f:\cC\to\cD$ such that
$(f(t_1),\ldots,f(t_k))\in\cU$ for every $\tp{t}\in\cT$.
Composing a $\cP$-coloring with $f$ shows that $\cQ$ colors every
$k$-graph that $\cP$ colors. For $\tp{t}=(t_1,\ldots,t_k)$, let
$\rev(\tp{t})=(t_k,\ldots,t_1)$, and let $\rev(\cP)$ have admissible
tuples $\rev(\tp{t})$ for $\tp{t}\in\cT$. Reversing the vertex order shows
that $\cP$ and $\rev(\cP)$ color exactly the same $k$-graphs.
The following palette classification theorem provides
a converse to these observations.

\begin{theorem}[{\cite[Theorem~1.6]{LinSunWangZhou}}]\label{thm:palette-classification}
Let $k\geq3$, and let $\cP$ and $\cQ$ be $k$-palettes. There exists
a $k$-graph that $\cP$ colors but $\cQ$ does not color if and only
if there is neither a palette homomorphism $\cP\to\cQ$ nor a
palette homomorphism $\cP\to\rev(\cQ)$.
\end{theorem}

\subsection{Homomorphisms and tight cycles}
Colorability is inherited by homomorphic preimages, and this is what
allows us to move between tight cycles of different lengths.

\begin{lemma}\label{prop:hom-pullback}
If $h:F\to H$ is a hypergraph homomorphism and $\cP$ colors $H$,
then $\cP$ colors $F$.
\end{lemma}
\begin{proof}
Let $\prec_H$ and $\varphi_H$ witness the coloring of $H$. Order
$V(F)$ by the $\prec_H$-order of the images under $h$, breaking ties
arbitrarily, and put $\varphi_F(S)=\varphi_H(h(S))$ for
$S\in\partial F$. Since $h$ is injective on every edge, the order
and the deleted-vertex ranks in an edge agree with those of its
image. Thus the edge receives the same admissible tuple as its
image.
\end{proof}

We recall a standard construction (see also
\cite[Proposition~2.3]{Sankar}). Let $b>k$, $t\geq1$, and $s\geq0$.
Repeating the cyclic vertex list of $\Cyc{k}{b}$ $t$ times gives a
homomorphism $\Cyc{k}{tb}\to\Cyc{k}{b}$. 
Moreover, duplicating a block of $k$ consecutive entries
preserves the homomorphism: every new $k$-window crossing
the two copies is a cyclic shift of that block.
Repeating this operation gives a homomorphism
$\Cyc{k}{tb+sk}\to\Cyc{k}{b}$.
Together with \cref{prop:hom-pullback}, this gives the following.
\begin{corollary}\label{cor:cycle-extension}
If a palette $\cP$ colors $\Cyc{k}{b}$, where $b>k$, then it colors
$\Cyc{k}{tb+sk}$ for all integers $t\geq1$ and $s\geq0$.
\end{corollary}

\subsection{Weighted densities and Lagrangians}\label{subsec:palette-lagrangians}
It is often easier to work with weighted colors than with the
density of a palette. For a palette $\cP=(\cC,\cT)$ and a probability vector
$w=(w_c)_{c\in\cC}$, define
\[
 \Lambda(\cP,w)=\sum_{(c_1,\ldots,c_k)\in\cT}\prod_{i=1}^k w_{c_i},
 \qquad
 \lambda(\cP)=\max_{\substack{w_c\geq0\\\sum_cw_c=1}}
                  \Lambda(\cP,w).
\]
We call these the \emph{weighted density} and the \emph{Lagrangian}
of $\cP$; a color that is repeated in a tuple contributes its weight
with multiplicity. The maximum exists by compactness, and the uniform
weighting shows that $\lambda(\cP)\geq d(\cP)$.

Lagrangians do not decrease under palette homomorphisms. Indeed, if
$f:\cP\to\cQ$ is a palette homomorphism and $w$ is a probability
vector on the colors of $\cP$, give each color $d$ of $\cQ$ the
weight $x_d=\sum_{c\in f^{-1}(d)}w_c$. Expanding the products in
$\Lambda(\cQ,x)$ produces the term of every admissible tuple of
$\cP$, and therefore
\begin{equation}\label{eq:hom-lagrangian}
 \Lambda(\cP,w)\leq\Lambda(\cQ,x),\qquad
 \lambda(\cP)\leq\lambda(\cQ).
\end{equation}

The next lemma shows that the palette Tur\'an density
can equivalently be defined using Lagrangians.

\begin{lemma}\label{cor:palette-lagrangian}
For every $k\geq3$ and every family $\mathcal F$ of $k$-graphs,
\[
 \pi_{k-2}(\mathcal F)=
 \sup\{\lambda(\cP):\cP\text{ is a $k$-palette coloring no member
 of }\mathcal F\}.
\]
In particular, a palette with Lagrangian greater than
$\pi_{k-2}(\mathcal F)$ colors a member of $\mathcal F$.
\end{lemma}
\begin{proof}
By \cref{thm:palette-density} and $d(\cP)\leq\lambda(\cP)$, only
the upper bound on the displayed supremum needs proof. Let
$\cP=(\cC,\cT)$ color no member of $\mathcal F$, and first suppose
that $w$ is rational. Choose $N$ with $n_c=Nw_c\in\mathbb Z$ for
all $c$. Replace color $c$ by $n_c$ copies, omitting it when
$n_c=0$, and admit precisely those tuples of copies whose
projections belong to $\cT$. This palette maps to $\cP$ and has
density
\[
 \frac1{N^k}\sum_{(c_1,\ldots,c_k)\in\cT}\prod_{i=1}^k n_{c_i}
 =\Lambda(\cP,w).
\]
Thus $\Lambda(\cP,w)\leq\pipal{k}(\mathcal F)$. Approximation by rational
vectors and continuity give this inequality for every $w$.
Taking maxima and applying \cref{thm:palette-density} proves the
claim.
\end{proof}

When the $\mathcal F$-hom-free $k$-graphs are exactly those colored
by a single finite palette, palette classification turns this into an
exact formula for $\pi_{k-2}(\mathcal F)$. This is how we shall
treat uniformity four.
\begin{lemma}\label{prop:finite-lagrangian}
Let $\mathcal F$ be a family of $k$-graphs, and let $\cQ$ be a
$k$-palette that colors a $k$-graph if and only if that graph is
$\mathcal F$-hom-free. Then
$\pi_{k-2}(\mathcal F)=\lambda(\cQ)$.
\end{lemma}
\begin{proof}
The palette $\cQ$ colors no member of $\mathcal F$, since no
member is $\mathcal F$-hom-free. Hence
\cref{cor:palette-lagrangian} gives
$\pi_{k-2}(\mathcal F)\geq\lambda(\cQ)$.

Conversely, let $\cP=(\cC,\cT)$ color no member of $\mathcal F$.
By \cref{prop:hom-pullback}, every $\cP$-colorable $k$-graph is
$\mathcal F$-hom-free, and is therefore $\cQ$-colorable.
\Cref{thm:palette-classification} gives a palette homomorphism
from $\cP$ to $\cQ$ or to $\rev(\cQ)$.
By \eqref{eq:hom-lagrangian} and
$\lambda(\rev(\cQ))=\lambda(\cQ)$, either case gives
$\lambda(\cP)\leq\lambda(\cQ)$.
Now apply \cref{cor:palette-lagrangian}.
\end{proof}

\section{Palette constructions for the lower bounds}\label{sec:lower-bounds}
We now give the two palettes behind the lower bounds in
\cref{thm:main,thm:all-families}. Each of them colors no tight cycle
in an entire residue class of lengths, so it provides a lower bound
both for the class and for every individual cycle in it.

\begin{lemma}\label{prop:max-lower}
Let $\cP_{\max}$ be the $k$-palette with color set $[k]$ and
admissible tuples $[k-1]^{k-1}\times\{k\}$. If $\ell>k\geq3$ and
$k\nmid\ell$, then $\cP_{\max}$ does not color $\Cyc{k}{\ell}$.
Consequently,
\[
 \pi_{k-2}(\Fam{k}{r})\geq\frac{(k-1)^{k-1}}{k^k} \qquad(r\in[k-1]).
\]
\end{lemma}
\begin{proof}
Suppose that $\cP_{\max}$ colors $\Cyc{k}{\ell}$, and let $\prec$
be the corresponding vertex order. For each $i\in\mathbb Z_\ell$,
let $p_i\in\{0,\ldots,k-1\}$ be the position of the largest vertex
of $e_i$ in the cyclic listing $(v_i,\ldots,v_{i+k-1})$.

In $e_i$, the set $S_i=e_i\setminus\{v_i\}$ has color $k$ if and
only if $p_i=0$. In $e_{i+1}$, the same set is obtained by deleting
$v_{i+k}$, so it has color $k$ if and only if $p_{i+1}=k-1$.
Thus these conditions are equivalent. If $p_i>0$, the largest
vertex remains in the next edge, and the entering vertex cannot
be largest; hence $p_{i+1}=p_i-1$. If $p_i=0$, then
$p_{i+1}=k-1$. Therefore $p_{i+1}\equiv p_i-1\pmod k$ for every
$i$. Going around the cycle gives $k\mid\ell$.

The palette has density $(k-1)^{k-1}/k^k$, so the random palette
construction gives the lower bound.
\end{proof}

For even $k$, let $\cP_{\pm}^{(k)}$ have color set $\mathbb Z_2$
and the two admissible tuples
\[
 (a+1,a,a+1,a,\ldots,a+1,a)\qquad(a\in\mathbb Z_2).
\]
Its density is $2^{1-k}$.
\begin{lemma}\label{lem:alternating-lower}
For every even integer $k\geq4$, the palette $\cP_{\pm}^{(k)}$ colors no
tight cycle of odd length. Consequently,
$\pi_{k-2}(\Cyc{k}{\ell})\geq2^{1-k}$ whenever $\ell>k$ is odd.
\end{lemma}
\begin{proof}
Suppose that $\cP_{\pm}^{(k)}$ colors $\Cyc{k}{\ell}$. For each
edge $e_i$, choose $a_i\in\mathbb Z_2$ so that coordinate $j$ of
its tuple has color $a_i+j$. Let $r_i$ be the rank of $v_i$ in
$e_i$, and let $s_i$ be the rank of $v_{i+k}$ in $e_{i+1}$.
Agreement on $S_i$ gives $a_i+r_i=a_{i+1}+s_i$ in $\mathbb Z_2$.

Let $\varepsilon_i\in\mathbb Z_2$ be the parity of the permutation
from the cyclic listing of $e_i$ to its increasing listing.
Removing the first vertex removes $r_i-1$ inversions, and inserting
the new last vertex adds $k-s_i$ inversions. Since $k$ is even,
\[
 \varepsilon_{i+1}-\varepsilon_i
 = (r_i-1)+(k-s_i)=1+r_i+s_i\quad\text{in }\mathbb Z_2.
\]
It follows that $a_{i+1}+\varepsilon_{i+1}=a_i+\varepsilon_i+1$.
These values alternate around the cycle, so $\ell$ is even.
The density of the palette gives the stated lower bound.
\end{proof}

For $k=4$, the two constructions give $27/256$ for lengths
congruent to $2$ modulo $4$ and $1/8$ for odd lengths. For $k\geq5$
we have $(k-1)^{k-1}/k^k>2^{1-k}$ (see \cref{lem:numerical}), so the
first construction is the better one in every nonzero residue class.
In all cases we obtain
\begin{equation}\label{eq:family-lower}
 \pi_{k-2}(\Fam{k}{r})\geq\delta_{k,r}
 \qquad(k\geq4,\ r\in[k-1]).
\end{equation}
The rest of the paper is devoted to the matching upper bounds.

\section{Upper bounds in uniformity four}
\label{sec:four}

In this section, we prove the upper bounds
$\pi_2(\Fam{4}{2})\le27/256$ and
$\pi_2(\Fam{4}{1}),\pi_2(\Fam{4}{3})\le1/8$; together with
\eqref{eq:family-lower} they establish \cref{thm:all-families} for
$k=4$. We express Sankar's characterization of
$\Fam{4}{r}$-hom-free $4$-graphs through a single finite palette
and then to compute the Lagrangian of that palette.

Throughout, $S_4$ is the symmetric group on $[4]=\{1,2,3,4\}$. An
\emph{$S_4$-set} is a set $A$ with a left action of $S_4$, written
$(\sigma,a)\mapsto\sigma a$, so that $(\sigma\rho)a=\sigma(\rho a)$.

\subsection{Accordant colorings and associated palettes}
\label{subsec:accordant-palettes}

Let $H$ be a $4$-graph, and let $\vec{E}(H)$ be the set of ordered
$4$-tuples whose underlying sets are edges of $H$.
For $\sigma\in S_4$ and $x=(x_1,x_2,x_3,x_4)\in\vec{E}(H)$, set
\(
    \sigma x
    =\bigl(x_{\sigma^{-1}(1)},x_{\sigma^{-1}(2)},
           x_{\sigma^{-1}(3)},x_{\sigma^{-1}(4)}\bigr).
\)
Let $A$ be a finite nonempty $S_4$-set.
An \emph{accordant $A$-coloring} of $H$ is a map
$\chi\colon\vec{E}(H)\to A$ satisfying the following:
\begin{enumerate}[label=(\alph*),ref=(\alph*)]
    \item\label{cond:accordant-a}
    $\chi(\sigma x)=\sigma\chi(x)$ for every $\sigma\in S_4$
    and every $x\in\vec{E}(H)$;

    \item\label{cond:accordant-b}
    ordered edges that agree in three coordinates have the same
    value under $\chi$.
\end{enumerate}

Sankar's characterization uses a specific $S_4$-set $A_\omega$,
which depends on a permutation $\omega\in S_4$ and which we now
describe.
For a subgroup $\Gamma\le S_4$ and $g\in S_4$, its conjugate is
$g\Gamma g^{-1}=\{g\gamma g^{-1}:\gamma\in\Gamma\}$, and we write
$[\Gamma]=\{g\Gamma g^{-1}:g\in S_4\}$ for its conjugacy class.
For $\omega\in S_4$, say that $\Gamma$ \emph{avoids
$\omega$-conjugates} if
\begin{equation}\label{eq:avoid-conjugates}
    \Gamma\cap\{g^{-1}\omega g:g\in S_4\}=\varnothing.
\end{equation}
Let $\mathcal{G}_\omega$ consist of the subgroups maximal under
inclusion subject to \eqref{eq:avoid-conjugates}.
Condition~\eqref{eq:avoid-conjugates} is equivalent to
$\omega\notin\bigcup_{\Gamma'\in[\Gamma]}\Gamma'$, so it is
invariant under conjugation of $\Gamma$, and $\mathcal G_\omega$ is
a union of conjugacy classes.
Choose one representative $\Gamma_i$ from each conjugacy class
in $\mathcal{G}_\omega$, so that
$\mathcal{G}_\omega=[\Gamma_1]\mathbin{\dot\cup}\cdots
\mathbin{\dot\cup}[\Gamma_m]$.

Writing $S_4/\Gamma_i$ for the set of left cosets of $\Gamma_i$,
we define $A_\omega$ to be the disjoint union
$\bigsqcup_{i=1}^{m}S_4/\Gamma_i$, on which $S_4$ acts by left
multiplication, $\sigma(g\Gamma_i)=(\sigma g)\Gamma_i$. (The
$\Gamma_i$ need not be normal, so $S_4/\Gamma_i$ is merely a set with
an $S_4$-action.)

Let $\tau=(1\,2\,3\,4)$. The case of Sankar's characterization
that we need reads as follows.

\begin{theorem}[{\cite[Theorem~3.4]{Sankar}}]
\label{thm:sankar-characterization}
For $s\in\{1,2,3\}$, a $4$-graph $H$ is
$\Fam{4}{s}$-hom-free if and only if it admits an
accordant $A_{\tau^s}$-coloring.
\end{theorem}

To pass from accordant colorings to palettes, we record how a
face of an edge sits inside the edge. For an edge
$e=\{x_1\prec x_2\prec x_3\prec x_4\}$ and $i\in[4]$, consider the
ordering that lists $e\setminus\{x_i\}$ increasingly and places
$x_i$ last.
The four resulting orderings, for $i=1,2,3,4$, are respectively
$(x_2,x_3,x_4,x_1)$, $(x_1,x_3,x_4,x_2)$,
$(x_1,x_2,x_4,x_3)$, and $(x_1,x_2,x_3,x_4)$.
Accordingly, put $\eta_1=\tau^{-1}=(1\,4\,3\,2)$,
$\eta_2=(2\,4\,3)$, $\eta_3=(3\,4)$, and
$\eta_4=\mathrm{id}$.
For a finite nonempty $S_4$-set $A$, define
\begin{equation}\label{eq:associated-palette}
    \mathcal{Q}(A)=(A,T_A),
    \qquad
    T_A=\{(\eta_1a,\eta_2a,\eta_3a,\eta_4a):a\in A\}.
\end{equation}

\begin{lemma}\label{lem:accordant-palette}
For every finite nonempty $S_4$-set $A$ and every $4$-graph $H$,
$\mathcal{Q}(A)$ colors $H$ if and only if $H$ admits an
accordant $A$-coloring.
\end{lemma}

\begin{proof}
Suppose first that $\chi$ is an accordant $A$-coloring, and fix a
linear order $\prec$ on $V(H)$.
For $S=\{y_1\prec y_2\prec y_3\}\in\partial H$, choose $z$ with
$S\cup\{z\}\in E(H)$ and set
\(
    \varphi(S)=\chi(y_1,y_2,y_3,z).
\)
This is independent of the choice of $z$ by
condition~\ref{cond:accordant-b}, since the first three coordinates
remain unchanged.
For an increasingly ordered edge $x=(x_1,x_2,x_3,x_4)$ with
underlying set $e$, set $a=\chi(x)$.
The choice of $\eta_i$ and condition~\ref{cond:accordant-a} give
\[
    \varphi(e\setminus\{x_i\})
    =\chi(\eta_i x)
    =\eta_i\chi(x)
    =\eta_i a
    \qquad\text{for every }i\in[4].
\]
Thus the ordered color tuple lies in $T_A$, so $\mathcal{Q}(A)$
colors $H$.

Conversely, suppose that $\mathcal{Q}(A)$ colors $H$, as witnessed
by $\prec$ and $\varphi$.
Each increasingly ordered edge $x$ has color tuple
$(\eta_1a,\eta_2a,\eta_3a,\eta_4a)$ for a unique $a\in A$,
since $\eta_4=\mathrm{id}$.
Set $\chi(x)=a$ and extend this definition equivariantly
to all orderings of the edge.
This is well defined, since every ordering of an edge is obtained
by a unique permutation of its increasing ordering.
For $\rho,\sigma\in S_4$, we have
\(
    \chi(\rho\sigma x)
    =(\rho\sigma)a
    =\rho(\sigma a)
    =\rho\chi(\sigma x),
\)
which proves condition~\ref{cond:accordant-a}.

To verify condition~\ref{cond:accordant-b}, first let
$y_1\prec y_2\prec y_3$ and choose any $z$ such that
$\{y_1,y_2,y_3,z\}\in E(H)$.
If $x$ is the increasing ordering of that edge and $i$ is the
rank of $z$ in $x$, then
$(y_1,y_2,y_3,z)=\eta_i x$.
By condition~\ref{cond:accordant-a}
and the definition of $\chi$ on increasingly ordered edges,
\[
    \chi(y_1,y_2,y_3,z)
    =\chi(\eta_i x)
    =\eta_i\chi(x)
    =\varphi(\{y_1,y_2,y_3\}).
\]
In particular, this value does not depend on $z$, even though
different choices of $z$ may have different ranks in their edges.

Now let $u,v\in\vec{E}(H)$ agree in three coordinates, and let $j$
be the remaining position. Write the three common vertices as
$y_1\prec y_2\prec y_3$, and choose $\rho\in S_4$ that moves position
$j$ to the last position and puts the common vertices in increasing
order in the first three positions. Then
$\rho u=(y_1,y_2,y_3,z)$ and $\rho v=(y_1,y_2,y_3,z')$ for suitable
$z,z'$, so the identity just proved gives $\chi(\rho u)=\chi(\rho v)$.
By condition~\ref{cond:accordant-a}, $\rho\chi(u)=\rho\chi(v)$, and
therefore $\chi(u)=\chi(v)$, which is condition~\ref{cond:accordant-b}.
Hence $\chi$ is an accordant $A$-coloring.
\end{proof}

Distinct $a\in A$ give distinct tuples in
\eqref{eq:associated-palette}, because their last entries differ.
Hence, for a probability vector $x=(x_a)_{a\in A}$, the weighted
density of $\mathcal Q(A)$ is
\[
 L_A(x)=\sum_{a\in A}\prod_{i=1}^{4}x_{\eta_i a},
\]
and $\lambda(\mathcal{Q}(A))$ is the maximum of $L_A$ over all
probability vectors.

By \cref{thm:sankar-characterization,lem:accordant-palette}, the
palette $\mathcal{Q}(A_{\tau^s})$ colors exactly the
$\Fam{4}{s}$-hom-free $4$-graphs, and
\cref{prop:finite-lagrangian} gives
\begin{equation}\label{eq:palette-density}
    \pi_2(\Fam{4}{s})
    =\lambda\bigl(\mathcal{Q}(A_{\tau^s})\bigr)
    \qquad(s\in\{1,2,3\}).
\end{equation}

\subsection{Computing the Lagrangians}

The maximal-subgroup classification of \cite[Corollaries~3.13 and~3.14 and Appendix~A]{Sankar}
gives
\[
 A_{\tau^2}\cong A^{(4)},\qquad
 A_{\tau}\cong A_{\tau^3}\cong A^{(2)}\dotcup A^{(4)}\dotcup A^{(6)},
\]
where $A^{(2)}=S_4/A_4$, $A^{(4)}=[4]$ and
$A^{(6)}=\binom{[4]}2$ have their natural $S_4$-actions.
In particular, $A_\tau$ and $A_{\tau^3}$ agree because $\tau$ and
$\tau^3$ are conjugate.

Every admissible tuple of $\mathcal Q(A)$ lies in a single
$S_4$-orbit. If $t_O$ is the weight placed on orbit $O$, its
contribution to $L_A$ is at most $t_O^4\lambda(\mathcal Q(O))$.
Since $\sum_O t_O^4\leq1$, with equality when all the weight is
on one orbit, we obtain
\[
 \lambda(\mathcal Q(A))=\max_O\lambda(\mathcal Q(O)).
\]

\begin{lemma}\label{lem:orbit-lagrangians}
We have $\lambda(\mathcal{Q}(A^{(2)}))=1/8$,
$\lambda(\mathcal{Q}(A^{(4)}))=27/256$, and
$\lambda(\mathcal{Q}(A^{(6)}))\le1/8$.
\end{lemma}

\begin{proof}
Write $A^{(2)}=\{c_0,c_1\}$ for the even and odd cosets. Then the permutations $\eta_1,\eta_3$ are
odd and $\eta_2,\eta_4$ are even, so $\mathcal{Q}(A^{(2)})$ has the
two admissible tuples $(c_1,c_0,c_1,c_0)$ and $(c_0,c_1,c_0,c_1)$.
If $c_0$ has weight $x$, then $L_{A^{(2)}}(x)=2x^2(1-x)^2\le 1/8$,
with equality for $x=1/2$. (This palette is precisely the
alternating palette of \cref{lem:alternating-lower} for $k=4$.)

For $A^{(4)}=[4]$, applying $\eta_1,\eta_2,\eta_3,\eta_4$ to a label
$a$ gives the following tuples:
\begin{enumerate}[label=(\roman*)]
    \item $a=1$ gives $(4,1,1,1)$;
    \item $a=2$ gives $(1,4,2,2)$;
    \item $a=3$ gives $(2,2,4,3)$;
    \item $a=4$ gives $(3,3,3,4)$.
\end{enumerate}
With weights $x_1,x_2,x_3,x_4$, the four monomials give
\[
    L_{A^{(4)}}(x)
    =x_1^3x_4+x_1x_2^2x_4+x_2^2x_3x_4+x_3^3x_4
    =x_4\bigl(x_1^3+x_3^3+x_2^2(x_1+x_3)\bigr).
\]
The expression in parentheses is at most
$(x_1+x_2+x_3)^3$. Thus $L_{A^{(4)}}(x)\leq x_4(1-x_4)^3\leq27/256$,
with equality at $x_1=3/4$, $x_4=1/4$ and $x_2=x_3=0$.

For $A^{(6)}=\binom{[4]}{2}$, write $ij$ for the unordered
color $\{i,j\}$, with $i<j$.
The six tuples and their monomials are as follows:
\begin{enumerate}[label=(\roman*)]
    \item $a=12$ gives $(14,14,12,12)$ and contributes
    $x_{12}^2x_{14}^2$;
    \item $a=13$ gives $(24,12,14,13)$ and contributes
    $x_{12}x_{13}x_{14}x_{24}$;
    \item $a=14$ gives $(34,13,13,14)$ and contributes
    $x_{13}^2x_{14}x_{34}$;
    \item $a=23$ gives $(12,24,24,23)$ and contributes
    $x_{12}x_{23}x_{24}^2$;
    \item $a=24$ gives $(13,34,23,24)$ and contributes
    $x_{13}x_{23}x_{24}x_{34}$;
    \item $a=34$ gives $(23,23,34,34)$ and contributes
    $x_{23}^2x_{34}^2$.
\end{enumerate}

For each $a\in A^{(6)}$, put
$s_a=\sum_{i=1}^4x_{\eta_i a}$.
Since no color occurs more than twice in any admissible
tuple, we have $s_a\le2$. Moreover, each $\eta_i$ acts
as a permutation on $A^{(6)}$, so $\sum_a s_a=4$.
By the AM-GM inequality,
\[
 L_{A^{(6)}}(x)
 \le\frac1{256}\sum_a s_a^4
 \le\frac8{256}\sum_a s_a
 =\frac18.
\]
\end{proof}

\begin{theorem}\label{thm:four-families}
We have
\[
 \pi_2(\Fam{4}{2})=27/256
 \quad\text{and}\quad
 \pi_2(\Fam{4}{1})=\pi_2(\Fam{4}{3})=1/8.
\]
\end{theorem}

\begin{proof}
Apply \eqref{eq:palette-density}, the orbit descriptions above,
and \cref{lem:orbit-lagrangians}.
\end{proof}

\section{Upper bounds in uniformity at least five}\label{sec:higher}
We now consider $k\geq5$. Sankar's characterization holds in every
uniformity, but for $k\geq5$ the relevant $S_k$-sets are harder to
describe, and we argue directly with palettes instead.
By \cref{cor:cycle-extension}, a palette that colors a cycle of length
$1$ modulo $k$ also colors cycles in every other nonzero residue
class, so it is enough to consider
$\Fam{k}{1}=\{\Cyc{k}{Nk+1}:N\geq1\}$.
\begin{theorem}\label{thm:higher-one}
Let $k\geq5$. Every palette of density greater than $(k-1)^{k-1}/k^k$ colors a
member of $\Fam{k}{1}$. 
\end{theorem}

Suppose for a contradiction that a $k$-palette $\cP=(\cC,\cT)$
colors no member of $\Fam{k}{1}$ and satisfies
\begin{equation}\label{eq:dense-palette}
 d(\cP)>\frac{(k-1)^{k-1}}{k^k}.
\end{equation}
Write $n=|\cC|$. The \emph{tuple graph} $G_{\mathrm{tup}}(\cP)$ has
vertex set $\cT$, with distinct tuples adjacent when they agree in
some coordinate. For a component $K$, write
\[
 \cC_j(K)=\{t_j:\tp{t}\in K\},\qquad
 \cC(K)=\bigcup_{j=1}^k\cC_j(K).
\]

The proof consists of three steps. We first establish a
separation property for the coordinate sets of each
component of $G_{\mathrm{tup}}(\cP)$. We then show that the largest
component is contained in a product
$\cB^{k-1}\times\cA$ with $\cA\cap\cB=\varnothing$.
Finally, we compare the tuples outside this component
with the tuples missing from the product.

\subsection{Coordinate separation}\label{subsec:separation}
Recall that the coordinate of $S_i=e_i\cap e_{i+1}$ in $e_i$ (or in
$e_{i+1}$) is the rank of the vertex deleted from that edge. Our
colorings of cycles in $\Fam{k}{1}$ are based on the following vertex
orders, which prescribe these ranks at selected faces.
\begin{lemma}\label{lem:cycle-order}
Let $N\geq2$, and let $p_0,\ldots,p_N\in[k]$ satisfy $p_0=1$ and $p_N=k$. Put
$L=Nk+1$. The vertices of $\Cyc{k}{L}$ admit a linear order with the following
properties.
\begin{enumerate}[label=\textup{(\roman*)}]
\item For every $0\leq s<N$, the set $S_{sk}$ has coordinate $p_s$ in $e_{sk}$ and coordinate $p_{s+1}$ in $e_{sk+1}$.
\item For every $0\leq s<N$ and $1\leq t<k$, the set $S_{sk+t}$ has the same coordinate in its two incident edges.
\item If $p_s=p_{s+1}$, then $S_{sk}$ also has the same coordinate in its two incident edges and $S_{sk},S_{sk+1},\ldots,S_{(s+1)k-1}$ use every coordinate in $[k]$ exactly once.
\item The set $S_{L-1}$ has coordinate $k$ in both $e_{L-1}$ and $e_0$.
\end{enumerate}
\end{lemma}
\begin{proof}
Write
\[
x_s=v_{sk}\quad(0\leq s\leq N),\qquad
 y_{s,t}=v_{sk+t}\quad(0\leq s<N,\ 1\leq t<k).
\]
Assign real numbers $h(x_s)=p_s-1/2$ and $h(y_{s,t})=t$, and order the
vertices by increasing $h$, breaking ties arbitrarily.

Every edge has distinct heights. Indeed, equal-height vertices
$y_{s,t}$ cannot lie in a common edge. The same holds for the
$x_s$, except possibly $x_N$ and $x_0$ at the cyclic junction;
these have different heights because $p_N=k$ and $p_0=1$.

The edge $e_{sk}=\{x_s,y_{s,1},\ldots,y_{s,k-1}\}$ contains one vertex of each
integral height $1,\ldots,k-1$ and $x_s$ of height $p_s-1/2$. Hence $x_s$ has
rank $p_s$ in $e_{sk}$. Similarly, $x_{s+1}$ has rank $p_{s+1}$ in
$e_{sk+1}=\{y_{s,1},\ldots,y_{s,k-1},x_{s+1}\}$. Deleting these vertices
proves~\textup{(i)}.

For $0\leq s\leq N-2$ and $1\leq t<k$, the transition at $S_{sk+t}$ replaces
$y_{s,t}$ by $y_{s+1,t}$. Both vertices have rank
\[
\begin{cases}
t,&t<p_{s+1},\\
t+1,&t\geq p_{s+1},
\end{cases}
\]
in their respective edges, since the other vertices consist of one
half-integral height $p_{s+1}-1/2$ and the integral heights different from
$t$. This proves~\textup{(ii)} for the case $0\leq s\leq N-2$ and $1\leq t<k$. If $p_s=p_{s+1}$,
these internal ranks are exactly $[k]\setminus\{p_s\}$, while $S_{sk}$ uses
$p_s$, proving~\textup{(iii)} for the same.

For $s= N-1$ and $1\leq t<k$, we have $p_N=k$ and $p_0=1$. The transition at $S_{(N-1)k+1}$
replaces $y_{N-1,1}$ by $x_0$, both of rank one. For $2\leq t<k$, it replaces
$y_{N-1,t}$ by $y_{0,t-1}$, both of rank $t$. Thus~\textup{(ii)} also holds
there. If $p_{N-1}=p_N=k$, the first intersection uses coordinate $k$ and the
remaining ones use $1,\ldots,k-1$, proving~\textup{(iii)}. Finally, $S_{L-1}$
is obtained by deleting $x_N$ from $e_{L-1}$ and $y_{0,k-1}$ from $e_0$; both
deleted vertices have rank $k$. This gives~\textup{(iv)}.
\end{proof}

The next lemma shows that, within each component, the colors used in the first coordinate and those used in the last coordinate are separated.

\begin{lemma}\label{lem:coordinate-partition}
For every component $K$ of $G_{\mathrm{tup}}(\cP)$, there is a partition $\cC(K)=\cA_K\dotcup \cB_K$ such that $\cC_k(K)\subseteq \cA_K$, $\cC_1(K)\subseteq \cB_K$, and every $\cC_j(K)$ lies entirely in one of these two parts.
\end{lemma}

\begin{proof}
Define a graph $J_K$ on $[k]$ by joining distinct $a,b$ whenever $\cC_a(K)\cap\cC_b(K)\ne\varnothing$. We first show that $1$ and $k$ lie in different components of $J_K$.

Suppose instead that $J_K$ contains a path $1=q_0,\ldots,q_m=k$.
For each $0\leq h<m$, choose $\tp{U}_h,\tp{V}_h\in K$ with
$(\tp{U}_h)_{q_h}=(\tp{V}_h)_{q_{h+1}}$, and put $\tp{U}_m=\tp{U}_0$.
Choose a path in the tuple graph from $\tp{V}_h$ to $\tp{U}_{h+1}$ for each $h$.

Build a coordinate sequence $p_0,\ldots,p_N$ starting at $p_0=1$.
For each $h$ in turn, append $q_{h+1}$ once for the switch from
$\tp{U}_h$ to $\tp{V}_h$, then once for each step of the path from $\tp{V}_h$ to
$\tp{U}_{h+1}$. If necessary, append $k$ to ensure $N\geq2$.
Apply \cref{lem:cycle-order} to this sequence.

For $0\le s<N$, consider the block of consecutive
intersections
\[
 S_{sk},S_{sk+1},\ldots,S_{(s+1)k-1}.
\]
By \cref{lem:cycle-order}, this block allows us to
perform either of the following operations.

\begin{enumerate}[label=(\alph*)]
\item If $U_{p_s}=V_{p_{s+1}}$, we may start with
tuple $\tp{U}$ on $e_{sk}$ and switch to $\tp{V}$ at $S_{sk}$,
keeping $\tp{V}$ throughout the rest of the block.

\item If $p_s=p_{s+1}$ and $\tp{U},\tp{V}$ agree in some
coordinate, we may switch from $\tp{U}$ to $\tp{V}$ at the
intersection corresponding to that coordinate.
\end{enumerate}

For each $h$, use an operation of type (a) to pass
from $\tp{U}_h$ to $\tp{V}_h$, changing the coordinate from
$q_h$ to $q_{h+1}$.
Then follow the path from $\tp{V}_h$ to $\tp{U}_{h+1}$ in
$G_{\mathrm{tup}}(\cP)$ by operations of type (b), keeping the
coordinate equal to $q_{h+1}$.
Keep tuple $\tp{U}_0$ throughout any padding block. The first and last
edges both receive $\tp{U}_0$, so part~\textup{(iv)} ensures agreement at
the cyclic junction. Since $Nk+1\geq2k+1$, the $S_i$ are the only
$(k-1)$-sets shared by two edges. The assignments therefore give
a coloring of $\Cyc{k}{Nk+1}$, a contradiction.

Let $I\subseteq[k]$ be the vertex set of the component of $J_K$ containing $k$, and put $\cA_K=\bigcup_{j\in I}\cC_j(K)$ and $\cB_K=\cC(K)\setminus\cA_K$. If $j\notin I$, then $\cC_j(K)$ meets none of the sets $\cC_i(K)$ with $i\in I$, by the definition of $J_K$. Thus every $\cC_j(K)$ is contained in one part, and $1\notin I$ gives the required separation of $\cC_1(K)$ and $\cC_k(K)$.
\end{proof}

\subsection{A large component}\label{subsec:large-component}
We next show that one component contains a large proportion of the
admissible tuples. 
List the components of $G_{\mathrm{tup}}(\cP)$ as $K_1,\ldots,K_s$, with
$|K_1|\geq\cdots\geq|K_s|$, and set
\[
x_{ij}=\frac{|\cC_j(K_i)|}{n},\qquad d_i=\frac{|K_i|}{n^k}.
\]
\begin{lemma}\label{lem:component-holder}
For each fixed $j$, the sets $\cC_j(K_1),\ldots,\cC_j(K_s)$ are pairwise disjoint. Moreover,
\[
\sum_{i=1}^s d_i^{1/k}\leq1.
\]
\end{lemma}
\begin{proof}
If some color belonged to both $\cC_j(K_i)$ and $\cC_j(K_{i'})$, then a tuple
of $K_i$ and a tuple of $K_{i'}$ would agree in coordinate $j$, so they would
be adjacent. This is impossible for distinct components. Thus $\sum_i
x_{ij}\leq1$ for each $j$.

Every tuple of $K_i$ chooses its $j$th entry from $\cC_j(K_i)$, so
$d_i\leq\prod_{j=1}^k x_{ij}$. H\"older's inequality gives
\[
\sum_i d_i^{1/k}
\leq\sum_i\prod_{j=1}^k x_{ij}^{1/k}
\leq\prod_{j=1}^k\left(\sum_i x_{ij}\right)^{1/k}
\leq1.
\qedhere
\]
\end{proof}

Set $\gamma_k=\frac{5(k-1)^{k-1}}{6k^k}$. We use the following elementary
estimates, which are proved in \cref{sec:analytic}.
\begin{lemma}\label{lem:numerical}
For every $k\geq5$,
\begin{align}
 2^{1-k}&<\frac{(k-1)^{k-1}}{k^k},\label{eq:num-alternating}\\
 (7/12)^k&<\gamma_k,\qquad
 (5/12)^k<\frac{(k-1)^{k-1}}{6k^k},\label{eq:num-split}\\
 \frac{4(k-2)^{k-2}}{k^k}&<\gamma_k,\label{eq:num-two-coordinates}\\
 \frac{2(k-2)^{k-1}}{k^k}&<\gamma_k.\label{eq:num-alpha}
\end{align}
\end{lemma}

\begin{lemma}\label{lem:large-component}
We have $d_1>\gamma_k$.
\end{lemma}
\begin{proof}
Suppose that $d_1\leq\gamma_k$, and put $z_i=d_i^{1/k}$. The components
partition $\cT$, so $d(\cP)=\sum_i z_i^k$. By~\cref{lem:component-holder},
$\sum_i z_i\leq1$, and $z_i\leq z_1$ for all $i$.

If $z_1\leq1/2$, then
\[
d(\cP)\leq z_1^{k-1}\sum_i z_i\leq2^{1-k}<\frac{(k-1)^{k-1}}{k^k},
\]
contradicting~\eqref{eq:dense-palette}. Thus $z_1>1/2$. Let $c=\gamma_k^{1/k}$, so $z_1\leq c$. Since
$\sum_{i\geq2}z_i\leq1-z_1$,
\[
d(\cP)\leq z_1^k+\left(\sum_{i\geq2}z_i\right)^k
\leq z_1^k+(1-z_1)^k.
\]
The function $x^k+(1-x)^k$ is increasing on $[1/2,1]$, and hence $d(\cP)\leq
c^k+(1-c)^k$. By~\eqref{eq:num-split}, $c>7/12$, so
\[
d(\cP)<\gamma_k+(5/12)^k<\gamma_k+\frac{(k-1)^{k-1}}{6k^k}=\frac{(k-1)^{k-1}}{k^k},
\]
again a contradiction.
\end{proof}

\begin{lemma}\label{lem:large-product}
After replacing $\cP$ by $\rev(\cP)$ if necessary, there is a partition
$\cC=\cA\dotcup \cB$ such that
\[
\cA=\cC_k(K_1),\qquad \cC_j(K_1)\subseteq \cB\quad(1\leq j<k).
\]
Writing $a=|\cA|$, $b=|\cB|$, $\alpha=a/n$, and $\beta=b/n=1-\alpha$, we have
\[
\gamma_k<\alpha<\frac2k,\qquad d_1\leq\alpha\beta^{k-1}.
\]
\end{lemma}
\begin{proof}
Let $\cC(K_1)=\cA_1\dotcup \cB_1$ be the partition
in~\cref{lem:coordinate-partition}, with $\cC_k(K_1)\subseteq \cA_1$. Let $r$
be the number of coordinates whose sets $\cC_j(K_1)$ lie in $\cA_1$, and put
$x=|\cA_1|/n$ and $y=|\cB_1|/n$. Since $\cC_1(K_1)\subseteq \cB_1$, we have
$1\leq r\leq k-1$. Counting coordinate choices and maximizing under $x+y\leq1$
gives
\[
d_1\leq x^r y^{k-r}\leq
\left(\frac rk\right)^r\left(1-\frac rk\right)^{k-r}.
\]
The last maximum follows by differentiating $x^r(1-x)^{k-r}$.
Moreover, the function
$f(r)=r\log r+(k-r)\log(k-r)$ satisfies
$f''(r)=1/r+1/(k-r)>0$ on $(0,k)$, so
$\log\bigl((r/k)^r(1-r/k)^{k-r}\bigr)=f(r)-k\log k$ is convex in $r$,
and its maximum over $r\in[2,k-2]$ is attained at an endpoint. 
Thus, if $2\leq r\leq k-2$, then
\[
d_1\leq\left(\frac2k\right)^2\left(1-\frac2k\right)^{k-2}
=\frac{4(k-2)^{k-2}}{k^k}<\gamma_k,
\]
contrary to~\cref{lem:large-component}. Thus $r\in\{1,k-1\}$.

Reversing the palette if necessary, we may assume $r=1$.
Reversal preserves colorability, density, and the tuple graph up
to isomorphism, and exchanges the first and last coordinates.
Set $\cA=\cC_k(K_1)$ and $\cB=\cC\setminus \cA$. Every
$\cC_j(K_1)$ with $j<k$ is contained in $\cB$, and counting coordinate choices
gives $d_1\leq\alpha\beta^{k-1}$. Since $d_1>\gamma_k$, we also have
$\alpha>\gamma_k$.

It remains to show that $\alpha<2/k$, which is clear if
$\alpha<1/k$. Otherwise, since $g(t)=t(1-t)^{k-1}$ is decreasing
on $[1/k,1]$, inequality~\eqref{eq:num-alpha} gives
\[
g(2/k)<\gamma_k<d_1\leq g(\alpha),
\]
which implies $\alpha<2/k$.
\end{proof}

\subsection{Comparing with the product palette}\label{subsec:product}
Put $\mathcal T^*=\cB^{k-1}\times\cA$, and write $\cC_j=\cC_j(K_1)$.
By \cref{lem:large-product}, $K_1\subseteq\mathcal T^*$. Set
\[
 \mathcal R=\cT\setminus K_1,\qquad
 \mathcal M=\mathcal T^*\setminus K_1.
\]
We will show that $|\mathcal M|>|\mathcal R|$ whenever
$\mathcal R\ne\varnothing$.

By \cref{lem:component-holder}, every $\tp{t}\in\mathcal R$ satisfies
\begin{equation}\label{eq:outside-coordinates}
 t_j\notin\cC_j\qquad(j\in[k]).
\end{equation}
In particular, $t_k\in\cB$, and
$t_j\in\cA\cup(\cB\setminus\cC_j)$ for $j<k$.  Let
\begin{equation}\label{eq:extension-quantities}
 \Phi=b^{k-2},\qquad
 \Omega=\prod_{j=2}^{k-1}(n-|\cC_j|),
\end{equation}
Fixing a color of $\cA$ in the last coordinate and a color of $\cB$ in any one of the first $k-1$ coordinates,
there are exactly $\Phi$ tuples in $\mathcal T^*$ with these entries.
On the other hand, after the first and last entries of a tuple in
$\mathcal R$ are fixed, \eqref{eq:outside-coordinates} gives
at most $\Omega$ choices for its intermediate entries.

\begin{lemma}\label{lem:extension-counts}
With the notation above, we have
\begin{equation}\label{eq:rho-bound}
 \frac{a\Phi}{n\Omega}>
 \begin{cases}
 1,&k=5,\\
 3,&k\geq6.
 \end{cases}
\end{equation}
In particular, $a\Phi>n\Omega$ and $\Phi>\Omega$.
\end{lemma}
\begin{proof}
Put $r=k-2$ and $x_j=|\cC_j|/n$. Since $x_k=\alpha$ and
$x_1\leq\beta$, we have
\[
 \prod_{j=2}^{k-1}x_j\geq\frac{d_1}{\alpha\beta}
 >\frac{\gamma_k}{\alpha\beta}>(1-2/k)^r.
\]
The last inequality follows from \eqref{eq:num-alpha} and
$\alpha\beta<(2/k)(1-2/k)$, since $\alpha<2/k<1/2$.
By AM--GM applied to the $1-x_j$ and then to the $x_j$,
\[
 (\Omega/n^r)^{1/r}\leq 1-\frac1r\sum_{j=2}^{k-1}x_j
 \leq 1-\left(\prod_{j=2}^{k-1}x_j\right)^{1/r}<2/k.
\]
Consequently, using $\alpha\beta^r\geq d_1>\gamma_k$,
\[
 \frac{a\Phi}{n\Omega}>
 \gamma_k(k/2)^r=\frac{5(k-1)^{k-1}}{6k^2\,2^{k-2}}.
\]
The ratio of successive values of the last expression is
$\frac{k^3}{2(k+1)^2}(k/(k-1))^{k-1}>1$ for $k\geq5$.
Its values at $k=5$ and $k=6$ are $16/15$ and $15625/3456$.
\end{proof}

\begin{lemma}\label{lem:odd-count}
If $k$ is odd and $\mathcal R\ne\varnothing$, then
$|\mathcal M|>|\mathcal R|$.
\end{lemma}
\begin{proof}
We first observe that no $\tp{q}\in K_1$ and $\tp{t}\in\mathcal R$ satisfy
$q_k=t_1$ and $q_1=t_k$. Otherwise, order the vertices of
$\Cyc{k}{k+2}$ as $v_0\prec\cdots\prec v_{k+1}$, assign $\tp{t}$ to
$e_1$, and assign $\tp{q}$ to every other edge. The face $S_0$ has
coordinate $1$ in $e_0$ and coordinate $k$ in $e_1$, and $S_1$ has
coordinate $1$ in $e_1$ and coordinate $k$ in $e_2$; the prescribed
colors agree there because $q_1=t_k$ and $t_1=q_k$. For
$2\leq i\leq k+1$, the vertices deleted from $e_i$ and $e_{i+1}$ to
obtain $S_i$ are $v_i$ and $v_{i-2}$ (indices modulo $k+2$), and a
direct check shows that both have rank $i-1$ in their respective
edges; since both edges receive $\tp{q}$, the colors agree. Hence these
assignments color $\Cyc{k}{k+2}$. Since $k$ is odd,
repeating this cycle $(k+1)/2$ times gives a colored cycle of
length $1$ modulo $k$, by \cref{cor:cycle-extension}, a
contradiction.

Set $\cD=\cB\setminus\cC_1$, $d=|\cD|$, and let
\[
 \mathcal E=\{(u,v)\in\cA\times\cC_1:
             t_1=u,\ t_k=v\text{ for some }\tp{t}\in\mathcal R\}.
\]
Every $\tp{t}\in\mathcal R$ has $t_1\in\cA\cup\cD$ and $t_k\in\cB$.
If $(t_1,t_k)\in\cA\times\cC_1$, the pair belongs to
$\mathcal E$. The remaining possibilities have either
$t_1\in\cA,t_k\in\cD$, with at most $ad$ choices, or
$t_1\in\cD,t_k\in\cB$, with at most $db$
choices. For each pair there are at most $\Omega$ extensions, so
\[
 |\mathcal R|\leq\bigl(|\mathcal E|+dn\bigr)\Omega.
\]

Every tuple of $\mathcal T^*$ whose first entry lies in $\cD$
is missing from $K_1$, giving $ad\Phi$ members of $\mathcal M$.
For each $(u,v) \in \mathcal{E}$, define
\(
    H_{u,v}
    = \{\tp{q} \in \mathcal{T}^{*} : q_1 = v,\ q_k = u\}.
\)
We have $|H_{u,v}| = \Phi$.
By the definition of $\mathcal{E}$, there exists
$\tp{t} \in \mathcal{R}$ with $t_1 = u$ and $t_k = v$.
If some $\tp{q} \in H_{u,v}$ belonged to $K_1$, then $q_k = u = t_1$ and $q_1 = v = t_k$,
contradicting the observation at the beginning of this proof.
Consequently,
\[
    |\mathcal{M}|
    \ge ad\Phi
        + \sum_{(u,v)\in\mathcal{E}} |H_{u,v}|
    = ad\Phi + |\mathcal{E}|\Phi
    = (|\mathcal{E}| + ad)\Phi.
\]

If $\mathcal R\ne\varnothing$, then $|\mathcal E|+d>0$. Using
\cref{lem:extension-counts}, we obtain
\[
 |\mathcal M|-|\mathcal R|
 \geq |\mathcal E|(\Phi-\Omega)
       +d\bigl(a\Phi-n\Omega\bigr)>0.
\]
\end{proof}

Now suppose that $k\geq6$ is even. The role of the single
obstruction above is played by the following configuration of three
admissible tuples.
\begin{lemma}\label{lem:even-obstruction}
If admissible tuples $\tp{t},\tp{u},\tp{v}\in \cT$ satisfy
\begin{equation}\label{eq:even-obstruction}
t_1=u_k,\qquad u_{k-1}=v_1,\qquad v_k=t_2,
\end{equation}
then $\cP$ colors $\Cyc{k}{2k+1}$.
\end{lemma}
\begin{proof}
Order the vertices of $\Cyc{k}{2k+1}$ from smallest to largest as
\begin{equation}\label{eq:even-cycle-order}
v_0,v_{k+1},v_{k-1},v_{2k-1},v_{k-2},v_{2k-2},\ldots,
 v_2,v_{k+2},v_1,v_k,v_{2k}.
\end{equation}
Assign $\tp{t}$ to $e_0$, $\tp{u}$ to $e_1$, and $\tp{v}$ to every remaining
edge. At $S_i=e_i\cap e_{i+1}$, the deleted vertices are $v_i$
and $v_{i+k}$, with subscripts modulo $2k+1$. Their ranks within
the two edges give the following coordinate pairs:
\begin{center}
\begin{tabular}{cc}
\toprule
$i$&coordinates in $(e_i,e_{i+1})$\\
\midrule
$0$&$(1,k)$\\
$1$&$(k-1,1)$\\
$2\leq i\leq k-1$&$(k+1-i,k+1-i)$\\
$k$&$(k,k)$\\
$k+1$&$(1,1)$\\
$k+2\leq i\leq2k-1$&$(2k+1-i,2k+1-i)$\\
$2k$&$(k,2)$\\
\bottomrule
\end{tabular}
\end{center}

The prescribed colors agree at $S_0$, $S_1$, and $S_{2k}$ by
\eqref{eq:even-obstruction}, and at every other face because both
incident edges receive $\tp{v}$ and the face has the same coordinate in
both. Since $2k+1\ge k+2$, the faces $S_i$ are the only
$(k-1)$-sets shared by two edges, so $\cP$ colors
$\Cyc{k}{2k+1}$.
\end{proof}

For $j\in\{1,2\}$, let $\cD_j=\cB\setminus \cC_j$ and $\Delta_j=|\cD_j|$. Partition $\mathcal R$ as
\begin{align*}
\mathcal R_1&=\{\tp{t}\in\mathcal R:t_1\in \cD_1\text{ or }(t_1\in \cA\text{ and }t_k\in \cD_1)\},\\*
\mathcal R_2&=\{\tp{t}\in\mathcal R\setminus\mathcal R_1:t_2\in \cD_2\},\\*
\mathcal R_{\cA\cA}&=\mathcal R\setminus(\mathcal R_1\cup\mathcal R_2).
\end{align*}
By~\eqref{eq:outside-coordinates}, every $\tp{t}\in\mathcal R_{\cA\cA}$ satisfies
\[
t_k\in \cC_1,\qquad t_1,t_2\in \cA.
\]
Let $\mathcal M_j=\{\tp{q}\in\mathcal T^*:q_j\in \cD_j\}$ for $j\in\{1,2\}$. These
sets are contained in $\mathcal M$, and
\begin{equation}\label{eq:Mj-count}
|\mathcal M_j|=a\Delta_j\Phi.
\end{equation}
The next count uses the two possible ways in which~\cref{lem:even-obstruction}
can force an entire collection of product tuples to be missing.
\begin{lemma}\label{lem:even-count}
If $k$ is even and $\mathcal R\ne\varnothing$, then $|\mathcal M|>|\mathcal R|$.
\end{lemma}
\begin{proof}
For $\tp{t}\in\mathcal R_1$ with $t_1\in \cD_1$, the ordered pair $(t_k,t_1)$ has
at most $\Delta_1 b$ choices. If $t_1\in \cA$ and $t_k\in \cD_1$, there are
at most $a\Delta_1$ choices. For either pair, there are at most $\Omega$ choices for coordinates $2,\ldots,k-1$. Thus
\[
|\mathcal R_1|\leq n\Delta_1\Omega.
\]
For $\tp{t}\in\mathcal R_2$, the fact that $\tp{t}\notin\mathcal R_1$ implies $t_1\in
\cA$ and $t_k\in \cC_1$. Since $t_2\in \cD_2$,
\[
|\mathcal R_2|\leq a|\cC_1|\Delta_2
 \prod_{j=3}^{k-1}(n-|\cC_j|).
\]
As $\cC_2\subseteq \cB$, we have $a\leq n-|\cC_2|$, while $|\cC_1|\leq n$.
Hence $|\mathcal R_2|\leq n\Delta_2\Omega$.

Put $\varrho=a\Phi/(n\Omega)>3$, where the inequality
is \cref{lem:extension-counts}. Equation~\eqref{eq:Mj-count} gives $|\mathcal
M_j|=\varrho n\Delta_j\Omega\geq3|\mathcal R_j|$ for $j=1,2$, with strict
inequality whenever $\mathcal R_j$ is nonempty.

For $\tp{t}\in\mathcal R_{\cA\cA}$, define
\[
\mathcal X(\tp{t})=\{\tp{q}\in\mathcal T^*:q_k=t_1,\ q_{k-1}=t_k\},\qquad
\mathcal Y(\tp{t})=\{\tp{q}\in\mathcal T^*:q_k=t_2,\ q_1=t_k\}.
\]
Each of these sets has exactly $\Phi$ elements. If both met $K_1$, choose
$\tp{u}\in\mathcal X(\tp{t})\cap K_1$ and $\tp{v}\in\mathcal Y(\tp{t})\cap K_1$. Then
\[
t_1=u_k,\qquad u_{k-1}=t_k=v_1,\qquad v_k=t_2,
\]
and~\cref{lem:even-obstruction} would imply that $\cP$ colors the forbidden
cycle $\Cyc{k}{2k+1}$. Therefore at least one of $\mathcal X(\tp{t}),\mathcal Y(\tp{t})$
is contained in $\mathcal M$. Choose one such set for each $\tp{t}\in\mathcal
R_{\cA\cA}$.

A set of the form $\mathcal X(\tp{t})$ is determined by $(t_1,t_k)$. For a fixed
pair, at most $\Omega$ tuples of $\mathcal R_{\cA\cA}$ have that pair. A set of the form $\mathcal Y(\tp{t})$ is
determined by $(t_2,t_k)$. For a fixed pair, the remaining entries have at
most
\(
a\prod_{j=3}^{k-1}(n-|\cC_j|)\leq\Omega
\)
choices. Thus at least $|\mathcal R_{\cA\cA}|/\Omega$ sets of the two forms
are selected. Distinct sets of
the form $\mathcal X(\tp{t})$ are disjoint, and the same holds for sets of the form
$\mathcal Y(\tp{t})$. Consequently, each tuple of $\mathcal T^*$ belongs to at most
two selected sets. If $\mathcal M_W$ is their union, then
\[
|\mathcal M_W|\geq\frac\Phi{2\Omega}|\mathcal R_{\cA\cA}|
=\frac{\varrho}{2\alpha}|\mathcal R_{\cA\cA}|.
\]
Since $\alpha<2/k$, we have $\varrho/(2\alpha)>\varrho k/4>3$. Therefore
$|\mathcal M_W|\geq3|\mathcal R_{\cA\cA}|$, with strict inequality if
$\mathcal R_{\cA\cA}\ne\varnothing$.

All three sets $\mathcal M_1,\mathcal M_2,\mathcal M_W$ lie in $\mathcal M$. Since at
least one of $\mathcal R_1,\mathcal R_2,\mathcal R_{\cA\cA}$ is nonempty, at
least one of the preceding inequalities is strict. Hence
\[
|\mathcal M|\geq
\frac{|\mathcal M_1|+|\mathcal M_2|+|\mathcal M_W|}{3}
>|\mathcal R_1|+|\mathcal R_2|+|\mathcal R_{\cA\cA}|=|\mathcal R|.
\qedhere
\]
\end{proof}

\begin{proof}[Proof of \cref{thm:higher-one}]
The lower bound follows from \cref{prop:max-lower}. For the upper
bound, \cref{lem:odd-count,lem:even-count} give
$|\mathcal R|\leq|\mathcal M|$, so $|\cT|\leq|\mathcal T^*|=ab^{k-1}$.
Therefore $d(\cP)\leq\alpha(1-\alpha)^{k-1}\leq\frac{(k-1)^{k-1}}{k^k}$,
contrary to \eqref{eq:dense-palette}.
\end{proof}

\begin{proof}[Proof of \cref{thm:all-families}]
The lower bound is \eqref{eq:family-lower}, and for $k=4$ the upper
bounds are \cref{thm:four-families}. Let $k\geq5$,
and let $\cP$ be a palette with $d(\cP)>\frac{(k-1)^{k-1}}{k^k}$. By
\cref{thm:higher-one}, $\cP$ colors a cycle $\Cyc{k}{b}$ with
$b\equiv1\pmod k$, and by \cref{cor:cycle-extension} it then colors
$\Cyc{k}{rb}\in\Fam{k}{r}$ for every $r\in[k-1]$. Hence
$\pipal{k}(\Fam{k}{r})\le\frac{(k-1)^{k-1}}{k^k}$, and
\cref{thm:palette-density} gives the upper bound.
\end{proof}

\section{From cycle families to individual cycles}\label{sec:individual}
The proof of \cref{thm:family-to-cycle} starts by merging colors
without decreasing the palette Lagrangian. We then shorten a
colored cycle in the resulting palette and lift it to the original
palette with a controlled increase in length.

\subsection{A graph on the colors}\label{subsec:color-graph}
The \emph{color graph} $G_{\mathrm{col}}(\cP)$ of a palette
$\cP=(\cC,\cT)$ is the graph on $\cC$ in which
two distinct colors $c,d$ are adjacent if there are two admissible
tuples that differ in exactly one coordinate, where their entries
are $c$ and $d$. We abbreviate this graph by $G$.

Let $w$ be a probability vector with $\Lambda(\cP,w)=\lambda(\cP)$.
Deleting the colors $c$ with $w_c=0$, together with all admissible
tuples containing them, does not change the Lagrangian, and the
restriction of $w$ is a maximizing vector with full support for the
smaller palette. It is therefore natural to consider palettes that
have a maximizing vector with full support.

\begin{lemma}\label{lem:color-graph}
Let $\cP=(\cC,\cT)$ be a $k$-palette with $\lambda(\cP)>0$, and
suppose that some probability vector $w$ with $w_c>0$ for all
$c\in\cC$ satisfies $\Lambda(\cP,w)=\lambda(\cP)$. Then the color
graph $G$ of $\cP$ satisfies
\[
    \alpha(G)\leq \frac{1}{\lambda(\cP)}.
\]
Consequently, $G$ has at most $\alpha(G)$ components, each of
diameter at most $2\alpha(G)-1$.
\end{lemma}

\begin{proof}
Since $w$ is an interior maximizer, the partial derivatives
$\partial\Lambda(\cP,w)/\partial w_c$ have a common value $\theta$.
Euler's identity gives
\[
 \theta=\sum_{c\in\cC}w_c\frac{\partial\Lambda(\cP,w)}{\partial w_c}
 =k\Lambda(\cP,w)=k\lambda(\cP).
\]

For $c\in\cC$, let $\mathcal I(c)$ be the set of pairs
$(j,\tp{z})\in[k]\times\cC^{k-1}$ such that inserting $c$ into $\tp{z}$ as the
$j$th entry gives an admissible tuple, that is,
$(z_1,\ldots,z_{j-1},c,z_j,\ldots,z_{k-1})\in\cT$. Give each pair $(j,\tp{z})$
weight $\nu(j,\tp{z})=\prod_{i=1}^{k-1}w_{z_i}$ and extend $\nu$ additively
to subsets. The total weight of $[k]\times\cC^{k-1}$ is $k$. Differentiating $\Lambda(\cP,w)$ term by
term shows that
\[
 \nu(\mathcal I(c))=\frac{\partial\Lambda(\cP,w)}{\partial w_c}
 =k\lambda(\cP)\qquad\text{for every }c\in\cC.
\]
If $c$ and $d$ are distinct and nonadjacent in $G$, then
$\mathcal I(c)\cap\mathcal I(d)=\varnothing$, since a common pair
$(j,\tp{z})$ would give two admissible tuples differing only in coordinate
$j$. Hence, for an independent set $I$ of $G$,
\[
 |I|\,k\lambda(\cP)=\sum_{c\in I}\nu(\mathcal I(c))\le k,
\]
which proves $\alpha(G)\le1/\lambda(\cP)$.

Choosing one color in each component gives an independent set, so
$G$ has at most $\alpha(G)$ components. Finally, if
$c_0,\ldots,c_m$ is a shortest path in $G$, then
$c_0,c_2,\ldots,c_{2\lfloor m/2\rfloor}$ are pairwise nonadjacent,
so $\lfloor m/2\rfloor+1\le\alpha(G)$ and $m\le2\alpha(G)-1$.
\end{proof}

We now merge the colors of each component. Let $\mathcal H$ be the
set of components of $G$, and let $\kappa:\cC\to\mathcal H$ map each
color to its component. The \emph{component palette} of $\cP$ is
\begin{equation}\label{eq:component-palette}
 \cQ=(\mathcal H,\cT_{\mathcal H}),\qquad
 \cT_{\mathcal H}=
 \{(\kappa(c_1),\ldots,\kappa(c_k)):(c_1,\ldots,c_k)\in\cT\}.
\end{equation}
Since $\kappa$ is a palette homomorphism, \eqref{eq:hom-lagrangian}
gives
\begin{equation}\label{eq:component-lagrangian}
 \lambda(\cQ)\geq\lambda(\cP).
\end{equation}
\subsection{Shortening a colored cycle}\label{subsec:shortening}

In a palette with $m$ colors, a shortest colored cycle in a given
residue class has length bounded in terms of $k$ and $m$. The idea is
to find two disjoint faces of the cycle with the same color and the
same position relative to a fixed face, and to cut out the part of
the cycle between them. Recording the relative position ensures that
the vertex orders on the two remaining pieces can be combined. To
combine them, we use the following elementary fact.

\begin{lemma}\label{lem:merge-orders}
Let $X$ and $Y$ be finite sets with linear orders $\prec_X$ and
$\prec_Y$ that coincide on $X\cap Y$. Then some linear order on
$X\cup Y$ extends both $\prec_X$ and $\prec_Y$.
\end{lemma}

\begin{proof}
The elements of $X\cap Y$ cut $X$ and $Y$ into the same number of
intervals, in matching order. Merge corresponding intervals of
$X\setminus Y$ and $Y\setminus X$ arbitrarily, keeping the orders
within each, and place the merged lists between the corresponding
elements of $X\cap Y$.
\end{proof}

\begin{lemma}\label{lem:shorten-cycle}
Let $\mathcal Q$ be a $k$-palette with $m$ colors, and
let $r\in[k-1]$. If $\mathcal Q$ colors a member of
$\mathcal F_r^{(k)}$, then it colors one of length at most
\[
    2k+km\frac{(2k-2)!}{(k-1)!}.
\]
\end{lemma}

\begin{proof}
Let $\Cyc{k}{b}$ be a shortest member of $\mathcal F_r^{(k)}$ that
$\mathcal Q$ colors, and fix a vertex order $\prec$ and a coloring
$\varphi$ of its shadow witnessing this. It is convenient to index
faces by their first vertex, so we write
$F_i=\{v_i,\ldots,v_{i+k-2}\}=e_{i-1}\cap e_i$ (thus $F_i=S_{i-1}$),
and we set $A=F_0$. Suppose, for a contradiction, that
$b>2k+km(2k-2)!/(k-1)!$.

For each $i$ with $k-1\leq i\leq b-k-2$, the face $F_i$ is disjoint
from $A$, and we record the residue of $i$ modulo $k$, the color
$\varphi(F_i)$, and the relative order of $A\cup F_i$ (with the
vertices of $F_i$ listed as $v_i,\ldots,v_{i+k-2}$). There are $k$
possible residues and $m$ possible colors.
Since $A$ and $F_i$ are disjoint and the order on $A$
is fixed, there are $\binom{2k-2}{k-1}$ ways to choose
the positions occupied by the vertices of $A$, and
$(k-1)!$ ways to arrange the vertices of $F_i$ in the
remaining positions. Hence the number of possible records is at most
\[
    km\binom{2k-2}{k-1}(k-1)!
    =km\frac{(2k-2)!}{(k-1)!}.
\]

Since there are $b-2k$ indices under consideration,
the pigeonhole principle gives two indices $i<j$
with identical records. In particular,
$i\equiv j\pmod{k}$, so that $j-i\geq k$ and $F_i\cap F_j=\varnothing$,
and $\varphi(F_i)=\varphi(F_j)$. Moreover, the bijection from
$A\cup F_j$ to $A\cup F_i$ that fixes $A$ and maps $v_{j+t}$ to
$v_{i+t}$ for $0\leq t\leq k-2$ preserves the order.

We now cut out the segment between $F_i$ and $F_j$, that is, we
consider the tight cycle with cyclic vertex list
\[
    v_0,\ldots,v_{i+k-2},\,v_{j+k-1},\ldots,v_{b-1}.
\]
It has length
$b'=b-(j-i)<b$, with $b'\equiv b\pmod{k}$.
By the choice of the index range, $b'\geq 2k+1$.

It remains to order the vertices of the new cycle.
Let $V_1=\{v_0,\ldots,v_{i+k-2}\}$ and
$V_2=A\cup\{v_j,\ldots,v_{b-1}\}$, both inheriting
the original order $\prec$. Define
$V_2'=(V_2\setminus F_j)\cup F_i$, and let
$\psi:V_2\to V_2'$ be the bijection mapping
$v_{j+t}$ to $v_{i+t}$ for $0\leq t\leq k-2$
and fixing all other vertices.

Equip $V_2'$ with the order transported by $\psi$, so that each
vertex of $F_i$ takes the place of the corresponding vertex of $F_j$.
Since $V_1\cap V_2'=A\cup F_i$ and the order records
of $i$ and $j$ are identical, the orders on $V_1$
and $V_2'$ coincide on their intersection.
By \cref{lem:merge-orders}, there is a linear
order $\prec'$ on $V_1\cup V_2'$ extending both orders.

Assign the original admissible tuples of
$e_0,\ldots,e_{i-1}$ and $e_j,\ldots,e_{b-1}$
to the corresponding edges of the new cycle.
The order $\prec'$ restricts to the original order on each of
these edges (via $\psi$ for the edges $e_j,\ldots,e_{b-1}$), so
every edge receives an admissible tuple.
Consecutive edges agree at the new junction $F_i$ because
$\varphi(F_i)=\varphi(F_j)$, and all other junctions, including $A$,
are unchanged. Thus we obtain a $\mathcal Q$-coloring of
$\Cyc{k}{b'}$.

As $b'<b$ and $b'\equiv r\pmod{k}$, this contradicts
the choice of $b$, completing the proof.
\end{proof}

\subsection{Recovering the original colors}\label{sec:lifting}
A colored cycle in the component palette $\cQ$ is not yet a colored
cycle in $\cP$: consecutive edges may use colors from the same
component that are different. The next lemma repairs this by
inserting, between consecutive edges, a tight path that walks along a
shortest path in the color graph.

\begin{lemma}\label{lem:lift-cycle}
Let $\cP$ be a $k$-palette, and suppose every component of its
color graph $G$ has diameter at most $D$. Let $\cQ$ be defined by
\eqref{eq:component-palette}. If $\cQ$ colors $\Cyc{k}{b}$, then
$\cP$ colors $\Cyc{k}{L}$ for some
\[
 L\equiv b\pmod k,\qquad L\leq b\bigl((D+1)k+1\bigr).
\]
\end{lemma}
\begin{proof}
Fix a $\cQ$-coloring of $\Cyc{k}{b}$. Assign distinct real
heights to its vertices according to the corresponding order,
and choose a representative admissible tuple of $\cP$ for each
edge tuple. Consider consecutive edges with cyclic listings
\[
 e=(z_0,z_1,\ldots,z_{k-1}),\qquad
 e'=(z_1,\ldots,z_{k-1},z_k),
\]
and representative tuples $\tp{U},\tp{V}$. Let $a,d$ be the coordinates of
their intersection in $e,e'$, respectively. The colors
$c=U_a$ and $c'=V_d$ project to the same color of $\cQ$, since the
$\cQ$-coloring agrees on the common face. Thus $c$ and $c'$ lie in
the same component of $G$. Choose a
shortest path $c=c_0,\ldots,c_m=c'$ in that component, where
$m\leq D$. For each $h\in[m]$, choose admissible tuples $\tp{A}_h,\tp{B}_h$
and a coordinate $j_h$ witnessing the corresponding graph edge:
\begin{equation}\label{eq:single-coordinate-change}
 (\tp{A}_h)_{j_h}=c_{h-1},\quad (\tp{B}_h)_{j_h}=c_h,\quad
 (\tp{A}_h)_s=(\tp{B}_h)_s\quad(s\ne j_h).
\end{equation}
Put $p_0=a$, $p_h=j_h$ for $h\in[m]$, and $p_{m+1}=d$.
Set $\tp{B}_0=\tp{U}$ and $\tp{A}_{m+1}=\tp{B}_{m+1}=\tp{V}$. Then
$(\tp{B}_{q-1})_{p_{q-1}}=(\tp{A}_q)_{p_q}$ for every $q\in[m+1]$.

Start a tight path with a copy
$W_0=(x_0,y_{0,1},\ldots,y_{0,k-1})$ of the cyclic listing of
$e$, using its heights. For each $q\in[m+1]$, append a block of
new vertices $x_q,y_{q,1},\ldots,y_{q,k-1}$. Give $y_{q,t}$ the
height of $z_t$. Choose the height of $x_q$ distinct from the
heights of $z_1,\ldots,z_{k-1}$, with exactly $p_q-1$ of them
below it.

Appending this block changes $W_{q-1}$ into
$W_q=(x_q,y_{q,1},\ldots,y_{q,k-1})$ in $k$ one-vertex
transitions. The first replaces $x_{q-1}$ by $x_q$, so the
intersection has coordinate pair $(p_{q-1},p_q)$. Each remaining
transition replaces a copy of some $z_t$ by a new copy at the
same height and therefore uses the same coordinate on both sides.
These internal transitions use each coordinate other than $p_q$
once. No edge contains equal heights.

At the first transition of block $q$, change from $\tp{B}_{q-1}$ to
$\tp{A}_q$, using $(\tp{B}_{q-1})_{p_{q-1}}=(\tp{A}_q)_{p_q}$. For $q\leq m$,
change from $\tp{A}_q$ to $\tp{B}_q$ at any one internal transition. Its
coordinate differs from $p_q=j_q$, so
\eqref{eq:single-coordinate-change} ensures agreement. Keep the
assigned tuple at all other transitions; in the last block we
already have $\tp{A}_{m+1}=\tp{B}_{m+1}=\tp{V}$. This also covers $m=0$.

Finally append a new vertex $z_k'$ at the height of $z_k$.
The last edge has cyclic listing
$(y_{m+1,1},\ldots,y_{m+1,k-1},z_k')$, with the same order as
$e'$. This transition deletes $x_{m+1}$ and inserts $z_k'$, both
of rank $d$ relative to the common vertices, so it keeps tuple
$\tp{V}$. There are $(m+1)k+1$ transitions in total, a number congruent
to one modulo $k$ and at most $(D+1)k+1$.

Construct such a path for every consecutive pair of original
edges, using the chosen representative at both occurrences of
each edge. Initially use distinct vertices in different paths.
Identify the terminal edge of each path with the initial edge of
the next, position by position in their cyclic listings, including
at the cyclic junction. Each path has at least $k+1$ transitions,
so its initial and terminal edges are disjoint. The identifications
therefore give a cyclic list of $L$ distinct vertices. Each path
has $k$ more vertices than transitions, and each identification
merges $k$ vertices. Thus $L$ is the sum of the transition counts.

The heights agree at every identification. Every $k$ consecutive
vertices of the resulting list belong to one of the paths, so no
edge contains equal heights. Breaking ties arbitrarily gives a
global order preserving every local rank. The tuples agree at
each consecutive-edge intersection, and $L\geq b(k+1)>2k$
ensures that there are no other shared $(k-1)$-sets. Thus they
give a $\cP$-coloring of $\Cyc{k}{L}$. Summing the transition
counts proves both asserted bounds.
\end{proof}

\subsection{A uniform length bound and the main theorem}\label{sec:main-proof}
The following bound depends only on $k$.

\begin{lemma}\label{cor:bounded-original-cycle}
Let $k\geq3$ and $r\in[k-1]$. Write $\theta=\pi_{k-2}(\Fam{k}{r})$ and put
\[
 N_k=\left\lfloor\frac{k^k}{(k-1)^{k-1}}\right\rfloor,
 \qquad
 M(k)=(2kN_k+1)\left(2k+kN_k\frac{(2k-2)!}{(k-1)!}\right).
\]
Every $k$-palette $\cP$ with $\lambda(\cP)>\theta$ colors a cycle
$\Cyc{k}{L}$ satisfying $L\equiv r\pmod k$ and $L\leq M(k)$.
\end{lemma}
\begin{proof}
Restrict $\cP$
to the support of a maximizing vector, preserving its Lagrangian.
It suffices to find the required coloring in this restriction.

By \cref{prop:max-lower}, $\theta\geq(k-1)^{k-1}/k^k$. Hence
\cref{lem:color-graph} gives $\alpha(G)<k^k/(k-1)^{k-1}$ and
hence $\alpha(G)\leq N_k$ for the color graph of the restricted
palette. Thus $G$ has at most $N_k$ components, each of diameter
at most $2N_k-1$. By \eqref{eq:component-lagrangian}, the component
palette $\cQ$ has at most $N_k$ colors and
$\lambda(\cQ)>\theta$.
\Cref{cor:palette-lagrangian} implies that
$\cQ$ colors a member of $\Fam{k}{r}$, and
\cref{lem:shorten-cycle} gives one of length
$b\leq2k+kN_k(2k-2)!/(k-1)!$.
Applying \cref{lem:lift-cycle} with $D=2N_k-1$ produces a cycle
colored by the restricted palette, and hence by the original one,
with $L\equiv b\equiv r\pmod k$ and
$L\leq b(2kN_k+1)\leq M(k)$.
\end{proof}

\begin{proof}[Proof of \cref{thm:family-to-cycle}]
Set $L(k)=M(k)$ from \cref{cor:bounded-original-cycle}.
Since $\Cyc{k}{\ell}$ belongs to $\Fam{k}{r}$, its density is at
least $\pi_{k-2}(\Fam{k}{r})$. For the reverse inequality, take
any palette with density greater than $\pi_{k-2}(\Fam{k}{r})$.
Its Lagrangian is at least its density, so \cref{cor:bounded-original-cycle}
gives a colored cycle of length at most $L(k)$ and congruent to
$r$ modulo $k$. By \cref{cor:cycle-extension}, the palette colors
$\Cyc{k}{\ell}$. Apply \cref{thm:palette-density}.
\end{proof}

\begin{proof}[Proof of \cref{thm:main}]
If $k\mid\ell$, then $\pi_{k-2}(\Cyc{k}{\ell})\leq\pi(\Cyc{k}{\ell})=0$.
Otherwise, \cref{thm:all-families,thm:family-to-cycle} give
\eqref{eq:main} with $\ell(k)=L(k)$.
\end{proof}

\section{Concluding remarks}\label{sec:conclusion}

We have determined the $(k-2)$-uniform Tur\'an density
of every sufficiently long $k$-uniform tight cycle.
For $k\ge5$, all sufficiently long cycles whose lengths
are not divisible by $k$ have the same density
$(k-1)^{k-1}/k^k$, extending the value $4/27$
in uniformity three. Uniformity four is exceptional,
with odd cycles and cycles of length two modulo four
having different densities.

An important ingredient of our proof is the equality
between the uniform Tur\'an density of a family of tight
cycles in a fixed residue class and that of each
sufficiently long member of the family.
This reduction is independent of the exact value of
the family density.

In recent unpublished work, Kr{\'a}l', Shu, Sun, and Zhou~\cite{KralShuSunZhou} have shown
that the formula in \cref{thm:main} holds for every $4$-uniform
tight cycle of length at least six. For $k\ge5$, our proof gives
the length threshold $M(k)$ in \cref{cor:bounded-original-cycle},
which is much larger than $k+2$.

\begin{problem}\label{prob:short-cycles}
Does
\[
 \pi_{k-2}(\Cyc{k}{\ell})=\delta_{k,r}
\]
hold for every $k\ge5$, every $r\in[k-1]$, and every
$\ell\ge k+2$ with $\ell\equiv r\pmod{k}$?
\end{problem}

\section*{Acknowledgments and Declaration on the use of AI}
Ander Lamaison would like to thank Professor Guanghui Wang for his warm hospitality during his research visit to Shandong University in winter 2025–2026. During this visit, we discussed the uniform Tur\'an density of tight
cycles and developed the tuple graph and the color graph used in
this paper. At that stage, we established the result for $k\ge5$
and sufficiently large $\ell$.

We subsequently used the GPT-5.5 model to help develop the proof for $k=4$.
We also used AI tools to assist in discussing proof strategies and improving exposition.
The authors have checked all statements, proofs and references and take full responsibility for the content of this paper.

\bibliographystyle{amsplain}
\bibliography{ref_checked}

@unpublished{KralShuSunZhou,
    AUTHOR = {Kr{\'a}l', D. and Shu, X. and Sun, G. and Zhou, W.},
     TITLE = {The $2$-uniform Tur\'an densities of $4$-uniform tight cycles},
      NOTE = {In preparation},
      YEAR = {2026}
}

@misc{BodnarLeonLiuPikhurko,
  author        = {Bodn{\'a}r, L. and Le{\'o}n, J. and Liu, X. and Pikhurko, O.},
  title         = {The {Tur{\'a}n} density of short tight cycles},
  year          = {2025},
  howpublished  = {Preprint, arXiv:2506.03223},
  eprint        = {2506.03223},
  archivePrefix = {arXiv},
  primaryClass  = {math.CO}
}

@misc{BucicTetrahedron,
  author        = {Buci{\'c}, M.},
  title         = {The uniform {Tur{\'a}n} density of the tetrahedron},
  year          = {2026},
  howpublished  = {Preprint, arXiv:2609.11802},
  eprint        = {2609.11802},
  archivePrefix = {arXiv},
  primaryClass  = {math.CO}
}

@article{BucicEtAl,
  author        = {Buci{\'c}, M. and Cooper, J. W. and Kr{\'a}l', D. and Mohr, S. and {Munh{\'a} Correia}, D.},
  title         = {Uniform {Tur{\'a}n} density of cycles},
  journal       = {Trans. Amer. Math. Soc.},
  volume        = {376},
  number        = {7},
  year          = {2023},
  pages         = {4765--4809},
  doi           = {10.1090/tran/8873}
}

@article{ChenSchulke,
  author        = {Chen, A. Y. and Sch{\"u}lke, B.},
  title         = {Beyond the broken tetrahedron},
  journal       = {Combin. Probab. Comput.},
  volume        = {35},
  number        = {1},
  year          = {2026},
  pages         = {59--70},
  doi           = {10.1017/S0963548325100199}
}

@misc{ChenHouLiuZhangZhao,
  author        = {Chen, W. and Hou, J. and Liu, X. and Zhang, Y. and Zhao, H.},
  title         = {{Tur{\'a}n} numbers of {$4$}-uniform tight even cycles minus one edge},
  year          = {2026},
  howpublished  = {Preprint, arXiv:2606.22828},
  eprint        = {2606.22828},
  archivePrefix = {arXiv},
  primaryClass  = {math.CO}
}

@article{ErdosMultipartite,
  author        = {Erd{\H{o}}s, P.},
  title         = {On extremal problems of graphs and generalized graphs},
  journal       = {Israel J. Math.},
  volume        = {2},
  number        = {3},
  year          = {1964},
  pages         = {183--190}
}

@article{ErdosSimonovits,
  author        = {Erd{\H{o}}s, P. and Simonovits, M.},
  title         = {A limit theorem in graph theory},
  journal       = {Studia Sci. Math. Hungar.},
  volume        = {1},
  year          = {1966},
  pages         = {51--57}
}

@article{ErdosSos,
  author        = {Erd{\H{o}}s, P. and S{\'o}s, V. T.},
  title         = {On {Ramsey--Tur{\'a}n} type theorems for hypergraphs},
  journal       = {Combinatorica},
  volume        = {2},
  number        = {3},
  year          = {1982},
  pages         = {289--295}
}

@article{ErdosStone,
  author        = {Erd{\H{o}}s, P. and Stone, A. H.},
  title         = {On the structure of linear graphs},
  journal       = {Bull. Amer. Math. Soc.},
  volume        = {52},
  year          = {1946},
  pages         = {1087--1091}
}

@inproceedings{ErdosHajnal1972,
  author        = {Erd{\H{o}}s, P. and Hajnal, A.},
  title         = {On {Ramsey}-like theorems. Problems and results},
  booktitle     = {Combinatorics (Proc. Conf. Combinatorial Math., Math. Inst., Oxford, 1972)},
  year          = {1972},
  pages         = {123--140},
  publisher     = {Inst. Math. Appl.},
  address       = {Southend-on-Sea}
}

@article{GarbeEtAl,
  author        = {Garbe, F. and Il'kovi{\v{c}}, D. and Kr{\'a}l', D. and Ku{\v{c}}er{\'a}k, F. and Lamaison, A.},
  title         = {Hypergraphs with uniform {Tur{\'a}n} density equal to {$8/27$}},
  journal       = {Combin. Probab. Comput.},
  volume        = {35},
  number        = {2},
  year          = {2026},
  pages         = {280--289}
}

@article{GarbeKralLamaison,
  author        = {Garbe, F. and Kr{\'a}l', D. and Lamaison, A.},
  title         = {Hypergraphs with minimum positive uniform {Tur{\'a}n} density},
  journal       = {Israel J. Math.},
  volume        = {259},
  number        = {2},
  year          = {2024},
  pages         = {701--726}
}

@article{GlebovKralVolec,
  author        = {Glebov, R. and Kr{\'a}l', D. and Volec, J.},
  title         = {A problem of {Erd{\H{o}}s} and {S{\'o}s} on {$3$}-graphs},
  journal       = {Israel J. Math.},
  volume        = {211},
  number        = {1},
  year          = {2016},
  pages         = {349--366}
}

@article{KamcevLetzterPokrovskiy,
  author        = {Kam{\v{c}}ev, N. and Letzter, S. and Pokrovskiy, A.},
  title         = {The {Tur{\'a}n} density of tight cycles in three-uniform hypergraphs},
  journal       = {Int. Math. Res. Not. IMRN},
  number        = {6},
  year          = {2024},
  pages         = {4804--4841},
  doi           = {10.1093/imrn/rnad177}
}

@incollection{KeevashSurvey,
  author        = {Keevash, P.},
  title         = {Hypergraph {Tur{\'a}n} problems},
  editor        = {Chapman, R.},
  booktitle     = {Surveys in Combinatorics 2011},
  series        = {London Mathematical Society Lecture Note Series},
  volume        = {392},
  year          = {2011},
  pages         = {83--140},
  publisher     = {Cambridge University Press},
  address       = {Cambridge},
  doi           = {10.1017/CBO9781139004114.004}
}

@misc{KielakEtAlTetrahedron,
  author        = {Kielak, B. and Kr{\'a}l', D. and Lamaison, A. and Liu, H. and Shu, X. and Wu, Z.},
  title         = {Solution of uniform {Tur{\'a}n's} tetrahedron problem},
  year          = {2026},
  howpublished  = {Preprint, arXiv:2609.08336},
  eprint        = {2609.08336},
  archivePrefix = {arXiv},
  primaryClass  = {math.CO}
}

@misc{KingPigaSalesSchulke,
  author        = {King, D. and Piga, S. and Sales, M. and Sch{\"u}lke, B.},
  title         = {On possible uniform {Tur{\'a}n} densities},
  year          = {2025},
  howpublished  = {Preprint, arXiv:2504.21220},
  eprint        = {2504.21220},
  archivePrefix = {arXiv},
  primaryClass  = {math.CO}
}

@misc{KingSalesSchulke,
  author        = {King, D. and Sales, M. and Sch{\"u}lke, B.},
  title         = {Lagrangians are attained as uniform {Tur{\'a}n} densities},
  year          = {2024},
  howpublished  = {Preprint, arXiv:2412.07297},
  eprint        = {2412.07297},
  archivePrefix = {arXiv},
  primaryClass  = {math.CO}
}

@article{KralEtAl,
  author        = {Kr{\'a}l', D. and Ku{\v{c}}er{\'a}k, F. and Lamaison, A. and Tardos, G.},
  title         = {Uniform {Tur{\'a}n} density---palette classification},
  journal       = {Random Structures Algorithms},
  volume        = {69},
  number        = {4},
  year          = {2026},
  pages         = {e70106},
  doi           = {10.1002/rsa.70106}
}

@misc{Lamaison,
  author        = {Lamaison, A.},
  title         = {Palettes determine uniform {Tur{\'a}n} density},
  year          = {2024},
  howpublished  = {Preprint, arXiv:2408.09643},
  eprint        = {2408.09643},
  archivePrefix = {arXiv},
  primaryClass  = {math.CO}
}

@misc{LamaisonWu,
  author        = {Lamaison, A. and Wu, Z.},
  title         = {The uniform {Tur{\'a}n} density of large stars},
  year          = {2024},
  howpublished  = {Preprint, arXiv:2409.03699},
  eprint        = {2409.03699},
  archivePrefix = {arXiv},
  primaryClass  = {math.CO}
}

@article{26Zhou,
  author  = {Li, H. and Lin, H. and Wang, G. and Zhou, W.},
  title   = {Hypergraphs with a quarter uniform {Tur{\'a}n} density},
  journal = {J. Oper. Res. Soc. China},
  volume  = {14},
  number  = {4},
  year    = {2026},
  pages   = {1387--1412},
  doi     = {10.1007/s40305-025-00619-7}
}

@misc{LinSunWangZhou,
  author        = {Lin, H. and Sun, G. and Wang, G. and Zhou, W.},
  title         = {Uniform {Tur{\'a}n} densities of {$k$}-uniform hypergraphs},
  year          = {2026},
  howpublished  = {Preprint, arXiv:2605.15105},
  eprint        = {2605.15105},
  archivePrefix = {arXiv},
  primaryClass  = {math.CO}
}

@article{LinWangZhou,
  author        = {Lin, H. and Wang, G. and Zhou, W.},
  title         = {The minimum positive uniform {Tur{\'a}n} density in uniformly dense {$k$}-uniform hypergraphs},
  journal       = {SIAM J. Discrete Math.},
  volume        = {39},
  number        = {4},
  year          = {2025},
  pages         = {2350--2378},
  doi           = {10.1137/24M1658218}
}

@misc{star-linzhou,
  author        = {Lin, H. and Zhou, W.},
  title         = {{Tur{\'a}n} densities of stars in uniformly dense hypergraphs},
  year          = {2025},
  howpublished  = {Preprint, arXiv:2510.12576},
  eprint        = {2510.12576},
  archivePrefix = {arXiv},
  primaryClass  = {math.CO}
}

@article{ReiherSurvey,
  author        = {Reiher, C.},
  title         = {Extremal problems in uniformly dense hypergraphs},
  journal       = {European J. Combin.},
  volume        = {88},
  year          = {2020},
  pages         = {Paper No.~103117}
}

@article{RRSZero,
  author        = {Reiher, C. and R{\"o}dl, V. and Schacht, M.},
  title         = {Hypergraphs with vanishing {Tur{\'a}n} density in uniformly dense hypergraphs},
  journal       = {J. Lond. Math. Soc. (2)},
  volume        = {97},
  number        = {1},
  year          = {2018},
  pages         = {77--97}
}

@article{RRSMantel,
  author        = {Reiher, C. and R{\"o}dl, V. and Schacht, M.},
  title         = {On a generalisation of {Mantel's} theorem to uniformly dense hypergraphs},
  journal       = {Int. Math. Res. Not. IMRN},
  number        = {16},
  year          = {2018},
  pages         = {4899--4941},
  doi           = {10.1093/imrn/rnx017}
}

@article{RRSK4minus,
  author        = {Reiher, C. and R{\"o}dl, V. and Schacht, M.},
  title         = {On a {Tur{\'a}n} problem in weakly quasirandom {$3$}-uniform hypergraphs},
  journal       = {J. Eur. Math. Soc.},
  volume        = {20},
  number        = {5},
  year          = {2018},
  pages         = {1139--1159}
}

@incollection{RRSSomeRemarks,
  author        = {Reiher, C. and R{\"o}dl, V. and Schacht, M.},
  title         = {Some remarks on {$\pi_{\wedge}$}},
  editor        = {Butler, S. and Cooper, J. and Hurlbert, G.},
  booktitle     = {Connections in Discrete Mathematics: A Celebration of the Work of Ron Graham},
  year          = {2018},
  pages         = {214--239},
  publisher     = {Cambridge University Press},
  address       = {Cambridge},
  doi           = {10.1017/9781316650295.014}
}

@article{Rodl1986,
  author        = {R{\"o}dl, V.},
  title         = {On universality of graphs with uniformly distributed edges},
  journal       = {Discrete Math.},
  volume        = {59},
  number        = {1--2},
  year          = {1986},
  pages         = {125--134}
}

@article{Sankar,
  author        = {Sankar, M.},
  title         = {The {Tur{\'a}n} density of {$4$}-uniform tight cycles},
  journal       = {Adv. Comb.},
  year          = {2026},
  pages         = {Paper No.~4, 57~pp.},
  doi           = {10.19086/aic.2026.4}
}

\appendix
\crefalias{section}{appendix}
\section{Analytic estimates for the largest component}\label{sec:analytic}
We prove \cref{lem:numerical}. Throughout
this appendix, $k\geq5$ and
$\gamma_k=\frac{5(k-1)^{k-1}}{6k^k}$.

\begin{proof}[Proof of \cref{lem:numerical}]
Put
\[
 \rho_k=\frac{k^{2k}}{(k-1)^{k-1}(k+1)^{k+1}}
 =\left(1+\frac1{k-1}\right)^{k-1}
  \left(1-\frac1{k+1}\right)^{k+1}.
\]
Both factors increase with $k$, and
$\rho_5=9765625/11943936>4/5$. Consequently, the successive
ratios of the three sequences
\[
 \frac{2^{k-1}(k-1)^{k-1}}{k^k},\qquad
 \frac{\gamma_k}{(7/12)^k},\qquad
 \frac{(k-1)^{k-1}}{6k^k(5/12)^k}
\]
are $2\rho_k$, $(12/7)\rho_k$, and $(12/5)\rho_k$, respectively,
and are all greater than one. At $k=5$, the desired comparisons
are
\[
 \frac1{16}<\frac{256}{3125},\qquad
 \frac{16807}{248832}<\frac{128}{1875},\qquad
 \frac{3125}{248832}<\frac{128}{9375}.
\]
This proves \eqref{eq:num-alternating} and \eqref{eq:num-split}.

Dividing the left-hand side of \eqref{eq:num-two-coordinates} by
$(k-1)^{k-1}/k^k$ gives
\[
 \frac4{k-1}\left(1-\frac1{k-1}\right)^{k-2}.
\]
For $k=5$ this is $27/64$. For $k\geq6$ it is at most $4/5$.
Similarly, the corresponding ratio in \eqref{eq:num-alpha} is
\[
 2\left(1-\frac1{k-1}\right)^{k-1}<\frac2e<\frac56.
\]
This proves the remaining estimates.
\end{proof}
\end{document}